\documentclass[10pt]{article}
\usepackage{preamble}

\title{\Large\bfseries\scshape homological stability for moduli spaces\\ of high-dimensional manifold triads}
\author{João Lobo Fernandes \quad\quad Vikram Nadig}
\date{}

\begin{document}

%\fontfamily{qbk}\selectfont %See https://pt.overleaf.com/learn/latex/Font_typefaces for their codes.

\maketitle

\begin{abstract}
    We prove a homological stability result for moduli spaces of compact manifold triads $(N,\partial^h N,\partial^vN)$ of dimension $2n+1\geq 7$ fixed on $\partial^v N$, where the stabilization is with respect to boundary connected sum with $S^n\times D^{n+1}$, provided $(N,\hb N)$ is $2$-connected. This extends previous results of Perlmutter to the case where $N$ has non-trivial fundamental group, and crucially relies on previous work of Friedrich in the even-dimensional case. Combined with previous work of the first author, it provides a computation of the homology of these moduli spaces in a range of degrees.
\end{abstract}

\tableofcontents

\section*{Introduction}

The phenomenon of homological stability in the study of the homotopy type of moduli spaces of high-dimensional manifolds has been heavily studied in recent years, since it was first observed by Galatius and Randal-Williams \cite{GRWI} for simply-connected even-dimensional manifolds, see e.g. \cite{Berglund2013,,kupershomstab,perlspheres,Perlmutter2016,Perlmutter2018,Krannich2019,Sierra2026}. The purpose of this paper is to improve on previous results on homological stability for moduli spaces of high-dimensional \textit{manifold triads}. A manifold triad is a compact smooth manifold $N$ together with a decomposition $\partial N=\hb N\cup \vb N$ into compact codimension $0$ submanifolds $\hb N$ and $\vb N$ such that $\hvb N\coloneqq \hb N\cap \vb N=\partial(\hb N)=\partial(\vb N).$ Given a manifold triad $N$, we denote by $\BDiff_{\vb}(N)$ the classifying space of the topological group of diffeomorphisms of $N$ which restrict to the identity on $\vb N$. We fix an integer $n\geq 3$. Our \textit{stabilizing object} will be the manifold $V_1\coloneqq S^n\times D^{n+1}$. We denote by $V_g$ its $g$-fold boundary connected sum for $g\geq 0$. Boundary connected sum with $V_1$ induces a map $s:\BDiff_{\vb}(N\natural V_g)\to \BDiff_{\vb}(N\natural V_{g+1})$ for any $(2n+1)$-dimensional manifold triad $N$ where $\hvb N\neq\emptyset$, by picking an embedded $(2n-1)$-disc in $\hvb N$. 

To state our main theorem, we recall from \cite[Defn. 6.3]{mirzaiivanderkallen} the definition of unitary stable rank $\usr(R)$ of a ring $R$ with an involution $\bar{(-)}:R\to R$ and a form parameter $(\varepsilon,\Lambda)$ in the sense of Bak \cite{bakforms} (see also \cref{quad mod section}). Given a $(2n+1)$-manifold triad $N$, we consider the ring $\ZZ[\pi_1(N)]$ with the involution induced by the orientation character $\omega_1:\pi_1(N)\to \ZZ^\times$ and $((-1)^n,\Lambda_{\min})$ as form parameter (see \cref{the quadratic module of immersed discs} for the definition). The main result of the present work is the following. 

\begin{mainteo}\label{main main}
    If $2n+1\geq 7$ and $N$ is a $(2n+1)$-dimensional manifold triad, where $N$ is connected, $\hvb N$ is non-empty, and $(N,\hb N)$ is $2$-connected, then the map 
    \[s_*:\H_k(\BDiff_{\vb}(N\natural V_g);\ZZ)\longrightarrow \H_k(\BDiff_{\vb}(N\natural V_{g+1});\ZZ)\]is an isomorphism for $2k\leq g-\usr(\ZZ[\pi_1(N)])-2$ and a surjection for $2k\leq g-\usr(\ZZ[\pi_1(N)]).$
\end{mainteo}

\begin{rmkno}
    We highlight the following points:
    \begin{enumerate}[label=(\textit{\roman*})]
        \item \cref{main main} extends a previous result of Perlmutter given by the special case of \cite[Thm. 2.7]{Perlmutter2018} for $m=2n+1$ and $p=q=n$, which states the above conclusion with the additional assumptions that $2n+1\geq 9$, $N$ is $2$-connected and $(N,\hb N)$ is $3$-connected. 
        \item Inspired by the results of \cite{GRWI} and \cite{Friedrich2017}, we actually prove a stronger version of \cref{main main}, which incorporates tangential structures and homology with abelian local coefficients in \cref{main with tang}. Additionally, we also obtain a \textit{cancellation result} for the stable diffeomorphism relation of $(2n+1)$-dimensional manifold triads (see also \cite[Cor. C]{joaoTriads}) in \cref{cancellation result}, which is inspired by \cite[Cor. 6.4]{GRWI} and \cite[Cor. 4.3]{Friedrich2017}.
        \item Upper bounds on the unitary stable rank of certain integral group rings are present in the work of Crowley and Sixt \cite{Crowley2010}. A group $G$ is \textit{polycyclic-by-finite} if there exists a sequence of subgroups
        \[1=G_0\vartriangleleft G_1\vartriangleleft G_2\vartriangleleft \cdots \vartriangleleft G_s= G\]such that $G_i/G_{i-1}$ is cyclic or finite. The number of infinite cyclic factors is an invariant of $G$ called the \textit{Hirsch length} and denoted by $h(G)$. Then \cite[Thm. 7.3]{Crowley2010} implies that $\usr(\ZZ[G])\leq h(G)+3$ for any polycyclic-by-finite group $G$, since $\usr(\ZZ[G])\leq \mathrm{asr}(\ZZ[G])+1$, by \cite[Rmk. 6.4]{mirzaiivanderkallen}, where $\mathrm{asr}(\ZZ[G])$ is the \textit{absolute stable rank} of $\ZZ[G]$ (see \cite[Defn. 7.1]{Crowley2010}).
        \item As an explicit example of our main result that is not covered by the aforementioned work of Perlmutter \cite{Perlmutter2018}, one may take $N\coloneq S^1\times D^{2n}$ with $\vb N\coloneqq S^1\times D^{2n-1}_+$. In this case, \cref{main main} implies that the map $s_*$ is an isomorphism for $2k\leq g-6$ and a surjection for $2k\leq g-4$, by the previous remark (as $h(\ZZ)=1$).
    \end{enumerate}
\end{rmkno}

\subsection*{Stable homology.} We can combine \cref{main main} with earlier work of the first author \cite{joaoTriads} to give a complete homotopy-theoretic formula for the homology of moduli spaces of manifold triads in a range. Let us introduce the necessary ingredients for this formula. We say that a factorization $(X,X')\to (Y,Y')\to (Z,Z')$ of a map of pairs $(X,X')\to (Z,Z')$ is a \textit{Moore--Postnikov $k$-factorization of pairs} if $X'\to Y'\to Z'$ is a Moore--Postnikov $k$-factorization and $X\cup_{X'} Y'\to Y\to Z$ a Moore--Postnikov $(k+1)$-factorization, both in the absolute sense. Such a factorization always exists, by \cite[Lemma 7.1.2]{joaoTriads}. Fix a Moore--Postnikov $n$-factorization of pairs $\Theta_N\circ l_N:(N,\hb N)\to (B,B^\partial)\to (\BO(2n+1),\BO(2n))$ of a compatible pair of tangent classifiers $\tau_N: (N,\hb N)\to (\BO(2n+1),\BO(2n))$. We denote by $\MTH_N$ the cofiber of the canonical map of Thom spectra $\Sigma^{-1}\MTh_{\hb N}\to \MTh_N$ induced by the map of pairs $\Theta_N=(\theta_N,\theta_{\hb N})$, where $\MTh_{N}$ denotes the Thom spectrum of the stable vector bundle $-\theta_N^*\gamma_{2n+1}$ and similarly for $\MTh_{\hb N}.$ The group-like monoid $G_N$ of self weak-equivalences of the pair $(B,B^\partial)$  under $(\vb N,\hvb N)$ and over $(\BO(2n+1),\BO(2n))$ acts on this spectrum. A parameterized version of the Pontrjagin--Thom construction for pairs yields a map
\begin{equation}\label{PT map}
    \BDiff_{\vb}(N_\infty)\to \left(\Omega^{\infty}\MTH_N\right)_{G_N}
\end{equation}where $\BDiff_{\vb}(N_\infty)$ denotes the homotopy colimit of iterating the maps $s$ over $g\geq 0$ and $(-)_{G_N}$ denotes the homotopy orbits of the action of $G_N$. Denote the unique path component hit by \eqref{PT map}  by $\left(\Omega^{\infty}_N\MTH_N\right)_{G_N}$.  Applying \cref{main main} together with the fact that homology takes filtered homotopy colimits to filtered colimits, we obtain the following corollary from \cite[Thm. A]{joaoTriads}. 

\begin{maincor}\label{main cor}
    Let $n$ and $N$ be as in \cref{main main}. Then the map induced by \eqref{PT map}
    \[\H_k(\BDiff_{\vb}(N\natural V_g);\ZZ)\to \H_k((\Omega^\infty_N\MTH_N)_{G_N};\ZZ)\]is an isomorphism for $2k\leq g-\usr(\ZZ[\pi_1(N)])-2$ and a surjection for $2k\leq g-\usr(\ZZ[\pi_1(N)]).$ 
\end{maincor}

As mentioned in the remark after \cite[Thm. A]{joaoTriads}, the right-hand side simplifies quite substantially, assuming stronger conditions on the triad $N$. For example, if the inclusions $\hb N\hookrightarrow N\hookleftarrow \vb N$ are equivalences, then $G_N$ is weakly contractible, and $\MTH_N$ is equivalent to the suspension spectrum $\Sigma^\infty_+B$, where $N\to B\to \BO(2n+1)$ is a Moore--Postnikov $n$-factorization of the map of spaces $N\to \BO(2n+1).$ See \cite[Section 7.2]{joaoTriads} for more computations of the right-hand side.

\begin{examno}
    As a concrete application of \cref{main cor}, we obtain a map of graded commutative $\QQ$-algebras 
    \[\QQ[(\QQ[t]/t^2\otimes \QQ[p_{\lceil(n+1)/4\rceil},\cdots, p_n])_{>0}]\to\H^*(\BDiff_{\vb}((S^1\times D^{2n})\natural V_g);\QQ)\]where $\QQ[-]$ denotes the free graded commutative $\QQ$-algebra, which is an isomorphism for $*\leq \frac{g}{2}-3$ and an injection for $*\leq \frac{g}{2}-2$. This follows by loc.cit. with \cite[Cor. 7.3.5]{joaoTriads} and the previous remark. 
\end{examno}

\subsection*{Strategy of proof.} We follow closely the proof of the analogous results \cite[Thm. 1.2]{GRWI} and \cite[Thm. C]{Friedrich2017} on moduli spaces of even-dimensional manifolds, which can be divided into two steps: first, reduce the main statement to an algebraic problem, and second, solve the algebraic problem. We now comment on these two steps in our specific case by analogy to the even-dimensional case.

\subsubsection*{From topology to algebra.} Roughly speaking, the reduction from topology to algebra in loc.cit. starts with recording an algebraic shadow of an even-dimensional manifold $M$ with boundary in the form of a \textit{quadratic module} $\I(M)$ \[I_{n}^\tn(M)\in \Mod_{\ZZ[\pi_1(M)]} \quad\quad\lambda:I_{n}^\tn(M)\otimes_{\ZZ[\pi_1(M)]} I_{n}^\tn(M)\to \ZZ[\pi_1(M)] \quad\quad \mu:I_{n}^\tn(M)\to \ZZ[\pi_1(M)]/\Lambda\]in the sense of Bak \cite{bakforms} over $\ZZ[\pi_1(M)]$ for a certain choice of \textit{form parameter} $(\varepsilon,\Lambda)$. More specifically, the underlying $\ZZ[\pi_1(M)]$-module $I^{\tn}_n(M)$ is defined as the set of regular homotopy classes of based immersions of $S^n$ into $M$ with trivial normal bundle. The maps $\lambda$ and $\mu$ are originally due to Wall \cite{wall1970surgery} and count intersections and self-intersections of immersions.

\vspace{3mm}
In our context, our choice of algebraic shadow is that of the \textit{quadratic module pair} (see \cref{quadratic module pair} below) which amounts to the data of a quadratic module $(M,\lambda,\mu)$ over a ring $R$ together with a map of $R$-modules $p:M'\to M$ such that $p^*\lambda$ and $p^*\mu$ vanish. 

For a $(2n+1)$-dimensional manifold triad $N$ where $(N,\hb N)$ is $2$-connected, we associate to it the quadratic module pair $\I(N)$ over $\ZZ[\pi_1(N)]$ given by $\I(\hb N)$ as defined above, together with the map of $\ZZ[\pi_1(N)]$-modules $\smash{r:I_{n+1}^\tn(N)\to I_{n}^\tn(\hb N)}$, where $\smash{I_{n+1}^\tn(N)}$ denotes the set of regular homotopy classes of based \textit{immersions of pairs} of $(D^{n+1},S^n)$ into $(N,\hb N)$  with trivial normal bundle, and the map $r$ is given by restricting the immersions to $S^n.$ 

\begin{rmkno}
    The fact that $\lambda$ and $\mu$ on $\I(\hb N)$ vanish when pulled-back along $r$ is reminiscent of the fact that for an oriented $(2n+1)$-manifold $W$ with boundary, then the intersection pairing $\lambda_W:\H_n(\partial W;\ZZ)\otimes \H_n(\partial W;\ZZ)\to \ZZ$ vanishes when pulled back to $\H_{n+1}(W,\partial W;\ZZ).$ When $(N,\hb N)$ is $2$-connected and $n\geq 3$, this vanishing follows from a \textit{stronger} result: any immersion of pairs $(D^{n+1},S^n)\looparrowright (N,\hb N)$ is regularly homotopic to an embedding, which we prove in \cref{quadratic module pair for triad} by adapting disjunction techniques of Botvinnik and Perlmutter (see \cite[Thm. C.3]{BP}).  
\end{rmkno}

Following the strategy of \cite{GRWI}, we are required to prove high connectivity of a certain simplicial complex $\K(N)$ of embedded copies of $V_1$ in $N$ (see \cref{the geometric complexes} below). In \cref{the geometric complex section}, we follow loc.cit. to reduce this statement to a statement about the connectivity of a certain complex $\Ka(\M)$ of embeddings of the \textit{hyperbolic quadratic module pair} $\hyp$ into any quadratic module pair $\M$, for any choice of ring $R$ and form parameter $(\epsilon, \Lambda)$ (see \cref{the algebraic complex} below). Here $\hyp$ is given by the quadratic module $H\coloneqq R\oplus R^*$ with the hyperbolic quadratic module structure and the map $R^*\hookrightarrow R\oplus R^*$ (see \cref{quad mod section} below).

\subsubsection*{Solving the algebraic problem.} To prove the aforementioned connectivity of $\Ka(\M)$, we start by reducing to the case where the map $p:M'\to M$ is injective, by observing that $\Ka(\M)$ can be exhibited as a \textit{complete join complex} in the sense of \cite[Defn. 3.2]{MR2736166} over $\Ka(\N)$ where $\N$ is another quadratic module pair satisfying the injectivity assumption. In the injective case, the complex $\Ka(\M)$ is closely related to one studied by Friedrich (see \cite[Section 3.1]{Friedrich2017}). We estimate the connectivity of $\Ka(\M)$ in this case by exploiting the ingredients of the proof of the analogous connectivity statement \cite[Thm. 3.4]{Friedrich2017}. As a byproduct of these efforts, we obtain homological stability for the groups $\Aut(\M)$ of automorphisms of a quadratic module pair $\M$ where the stabilization is given by direct sum with $\hyp$, see \cref{alghomstab}. In the case where $\M$ is a hyperbolic module, we identify the stable homology as the homology of the K-theory space of $R$, see \cref{cor on stable alg}. 

\subsection*{Acknowledgements.} JLF would like to thank Manuel Krannich for suggesting this problem to him. We would like to thank Manuel Krannich and Oscar Randal-Williams for valuable discussions. VN would also like to thank Fabian Hebestreit and Victor Saunier for helpful discussions around the proof of Corollary \ref{cor on stable alg}. 

JLF was supported by the Deutsche Forschungsgemeinschaft (DFG, German Research Foundation) through
the Research Training Group DFG 281869850 (RTG 2229) and partially by the European Union through the ERC
grant MaFC (101221003) and by the CRC~1785 \emph{Generalised Motivic Methods in Geometry} (Universit\"at Regensburg, funded by the DFG). VN was supported by the Deutsche Forschungsgemeinschaft through the collaborative research centre “Integral structures in Geometry and Representation Theory”
(grant no. TRR 358–491392403) at the University of Bielefeld.

\subsection*{AI Declaration.} Claude Opus 5.5 was used to find references and generate multiple referee reports for a previous draft, which are available upon request. The changes suggested by these reports that were implemented consisted of typos and minor mathematical mistakes. All mathematical ideas are due to the authors.

%\section{Introduction}
\section{Algebra}

Let $R$ be a ring with an anti-involution $\bar{(-)}:R\to R$, that is an abelian group homomorphism satisfying $\bar{\bar{r}}=r$ and $\overline{rs}=\bar{s}\bar{r}.$ We will refer to right $R$-modules simply as $R$-modules.

\subsection{Quadratic module pairs.}\label{quad mod section}

%define quadratic modules with lagrangians
%make it into a monoidal category
%prove the axioms of Randal-Williams--Wahl

A \textit{form parameter}, a term we will use in the sense of \cite{bakforms}, on $R$ is a pair $(\varepsilon,\Lambda)$ of a unit $\varepsilon\in R$ which is central and satisfies $\bar{\varepsilon}=\varepsilon^{-1}$, and a subgroup $\Lambda$ of $(R,+)$ satisfying $\Lambda_{\min}\subseteq \Lambda\subseteq \Lambda_{\max}$ and $\bar{r}\Lambda r\subseteq \Lambda$, where $\Lambda_{\min}\coloneqq\{r-\varepsilon\bar{r}|~r\in R\}$ and $\Lambda_{\max}\coloneqq \{r\in R|~\varepsilon\bar{r}=-r\}$. Associated to a form parameter is a corresponding notion of quadratic modules\footnote{More commonly referred to as quadratic forms.}. For our purposes, we will need to consider the following relative variant of that notion:

\begin{defn}[Quadratic module pair]\label{quadratic module pair}
    Let $(\varepsilon, \Lambda)$ be a form parameter. An $(\varepsilon,\Lambda)$-\textit{quadratic module pair} is a triple $(p_{\M} \colon M'\to M,\lambda,\mu)$, where $p_\M$ is a map of right $R$-modules, $\lambda \colon M\times M\to R$ is a sesquilinear form (antilinear in the first variable and linear in the second), and $\mu \colon M\to R/\Lambda$ is a map of sets satisfying:
    \begin{enumerate}[label=(\arabic*)]
        \item $\lambda(x,y)=\varepsilon\overline{\lambda(y,x)}$ for $x,y\in M;$
        \item $\mu(x\cdot a)=\bar{a}\mu(x)a$ for $a\in R$ and $x\in M$;
        \item $\mu(x+y)=\mu(x)+\mu(y)+\lambda(x,y)$ mod $\Lambda;$
        \item $\lambda(x,x) = \mu(x) + \epsilon\overline{\mu(x)}$ mod $\Lambda;$
        \item $p_{\M}^*\lambda \colon M'\times M'\to R$ and $p_{\M}^*\mu \colon M'\to R/\Lambda$ vanish.
    \end{enumerate}
    
    A \textit{map of quadratic module pairs} $f \colon (p_{\M} \colon M'\to M, \lambda_{\M},\mu_{\M})\to (p_{\N} \colon N'\to N,\lambda_{\N},\mu_{\N})$ is the data of right $R$-module maps $f_0 \colon M'\to N'$ and $f_1 \colon M\to N$ such that $f_1\circ p_{\M}=p_{\N}\circ f_0$ and that $f_1$ is a map of quadratic modules. We will typically denote a quadratic module pair $(p_{\M} \colon M'\to M,\lambda,\mu)$ simply by $\M$. 
\end{defn}
Quadratic module pairs assemble into a category $\text{QModPair}_R$ %feel free to change this name
endowed with forgetful functors to the categories $\text{QMod}_R$ of quadratic modules and $\text{Mod}_R$ of ordinary $R$-modules, given by $\M \mapsto M$ and $\M \mapsto M'$, respectively. We will refer to $M$ as the underlying quadratic module of $\M$.

 Of particular importance to us is the hyperbolic functor $\hyp \colon \text{Mod}_R^{\simeq} \to \text{QModPair}_R^{\simeq}$, defined on maximal groupoids as follows. For $M \in \text{Mod}_R$, the underlying map of $R$-modules of $\hyp(M)$ is given by the summand inclusion $M^{*} \hookrightarrow M \oplus M^{*}$, where $M^{*} \coloneqq \Hom_R(M,R)$. We define the inner product $\lambda$ by declaring both $\lambda(M,M)=0$ and $\lambda(M^{*},M^{*}) = 0$, and setting $\lambda(m,\psi) = \psi(m)$ for $\psi \in M^{*}$ and $m \in M$. Lastly, we specify the quadratic map $\mu \colon M \oplus M^{*} \to R/ \Lambda$ by asking that its restrictions to $M$ and $M^{*}$ vanish. For an isomorphism $f \colon M \to N$, we set $\hyp(f) \coloneq f \oplus (f^{*})^{-1}$.

 Observe that (objectwise) direct sum induces a symmetric monoidal structure on $\text{QModPair}_R$. The functor $\hyp$ thus admits a symmetric monoidal refinement for the direct sum monoidal structure on $\text{Mod}_R$. For brevity, we will write $\hyp^{g}$ for $\hyp(R^g) = \hyp(R)^{g}$, for $g \geq 0$, and $H^g$ for the underlying quadratic module.
%I think this is unnecessary in light of the previous discussion.
%\begin{defn}\label{direct sum orthogonal hyperbolic}
    %Let $(\varepsilon, \Lambda)$ be a form parameter. The following constructions are natural generalizations of classical notions from the theory of quadratic modules:
    %\begin{enumerate}
        %\item (Direct sum) Let $\M_1=(p_1:N_1\to M_1,\lambda_1,\mu_1)$ and $\M_2=(p_2:N_2\to M_2,\lambda_2,\mu_2)$ be quadratic module pairs, then its \textit{direct sum} $\M_1\oplus \M_2$ is the quadratic module pair $(p_1\oplus p_2:N_1\oplus N_2\to M_1\oplus M_2,\lambda_1\oplus \lambda_2,\mu_1\oplus \mu_2)$ where 
       % \begin{align*}
           % (\lambda_1\oplus\lambda_2)((m_1,m_2),(m_1',m_2')) &\coloneqq \lambda_1(m_1,m_1')+ \lambda_2(m_2,m_2') \\
           % (\mu_1\oplus\mu_2)(m_1,m_2) &\coloneqq \mu_1(m_1)+\mu_2(m_2) 
        %\end{align*}
        %\item (Orthogonal submodules) Two submodules $\A,\BB\subset \M$ are \textit{orthogonal} if $\lambda(M_{\A},M_{\BB})$ vanishes. %Observe that this condition implies that $\A\oplus \BB\to \M$ induced by the inclusions of $\A$ and $\B$ is an injective module map.!! Only true when A,B are non degenerate and the p_A and p_B are inclusions.
        %\item (Hyperbolic module) Let $\hyp=\hyp_R$ denote the quadratic module pair $(\iota:R\{f\}\hookrightarrow R\{e,f\},\lambda,\mu)$ determined by $\lambda(e,e)=0=\lambda(f,f)$, $\lambda(e,f)=1$ and $\mu(e)=0=\mu(f).$ We write $\hyp^g$ for the $g$-fold direct sum of $\hyp$. 
    %\end{enumerate}
    
    %\end{defn}

Given an $(\varepsilon,\Lambda)$-quadratic module pair $\M$, we define the \textit{Witt index} of $\M$ as
\[g(\M)\coloneqq \sup \{g\in \NN\mid \text{there exists a morphism } \hyp^g\to \M\}\]and the \textit{stable Witt index} of $\M$ as $\bar{g}(\M)\coloneqq \sup \{g(\M\oplus \hyp^k)-k\mid k\geq 0\}$. We remark that the (stable) Witt index of a quadratic module pair is bounded above by the (stable) Witt index of its underlying quadratic module, as defined in \cite{Friedrich2017}.

\begin{rmk}\label{morphism from nondegenerate means split injective}
    Let $\N$ be a quadratic module pair such that its underlying quadratic module $N$ is non-degenerate, i.e., that the adjoint to the pairing $\lambda_{\N}^{*} \colon N \to N^{*}$ is an isomorphism. Let $f \colon \N \to \M$ be a map of quadratic module pairs. The map $N \to M$ induced by $f$ on underlying quadratic modules canonically identifies with a summand inclusion of quadratic modules: the composite $N \to M \to M^{*} \to N^{*}$ induced by the adjoint of the pairing on $M$ is an isomorphism. If $p_{\N}$ is additionally a split injection, then a choice of splitting $s_{\N}$ induces a splitting of the map $N' \to M'$. If $\N = \hyp(T)$, for a projective module $T$, then the projection $T \oplus T^{*} \to T^{*}$ is a canonical splitting of $p_{\N}$. One can verify in this case that the induced splittings $M \to N$ and $M' \to N'$ are compatible, so that $f$ identifies canonically with a direct summand inclusion. Therefore, for any quadratic module pair $\M$ with finite Witt index, one can find a decomposition $$\M \cong \hyp^{g(\M)} \oplus \hat{\M}$$ in the category $\text{QModPair}_R$.
\end{rmk}
 \begin{defn}\label{basicstuff}
   Let $\M$ be a quadratic module pair. Let $v$ be an element of $M$. We will say that $v$ is: \begin{itemize}
       \item \textit{isotropic} if $\mu(v) = 0$
       \item \textit{unimodular} if $v$ generates a free summand of $M$, and $\lambda$-\textit{unimodular} if there exists $w \in M$ with $\lambda(w,v) = 1$;
       \item \textit{marked} if it is in the image of $p_\M$.
   \end{itemize}
\end{defn}

    The image of the identity on $R$ under the inclusion $R^{*} \hookrightarrow R \oplus R^{*}$ is a marked isotropic $\lambda$-unimodular vector in $H$, and we will refer to it as the standard marked isotropic $\lambda$-unimodular vector in $H$, and denote it by $f$. Let $e \in H$ denote the image of $1 \in R$ under the canonical inclusion $R \hookrightarrow H$; it satisfies $\lambda(e,f) = 1$ and $\mu(e) = 0$. The vectors $e$ and $f$ constitute a linear basis of $H$, and extending this yields a linear basis $e_1,...,e_k,f_1,...,f_k$ of $H^k$ satisfying $\lambda(e_i,f_j) = \delta_{ij}, \mu(e_i) = 0, \mu(f_j) = 0$ for all $i,j \in \{1,...,k\}$. 
    
\begin{rmk}\label{useoncelater}    For future reference, we record that a morphism of $\hyp$ into a quadratic module pair $\M$ is precisely the data of an embedding of $H$ into $M$, together with a choice of lift of the image of the standard marked isotropic $\lambda$-unimodular vector along $p_{\M}$. 
Such a lift is automatically unimodular. 
\end{rmk}
\begin{rmk}\label{easycite}We could have equivalently defined $\hyp^{k}$ by marking the span $\langle e_1,...,e_k \rangle \subset H^k$ instead of the span $\langle f_1,...,f_k \rangle \subset H^k$ as we have done. Indeed, there is an automorphism of $H^k$ given by $e_i \mapsto f_i$ and $f_i \mapsto \overline{\varepsilon} e_i$ for $i = 1,...,k$.
\end{rmk}

A useful means to construct automorphisms of a quadratic module is the formalism of orthogonal transvections. We recall the definition (see \cite[Sec. 7]{MR928496}):
\begin{defn}\label{transvection} (Orthogonal transvections)
    Let $M$ be a quadratic module and $e \in M$ be an isotropic $\lambda$-unimodular vector. Let $u \in M$ be an element satisfying $\lambda(e,u) = 0$. Let $x \in R$ be such that its image in $R/ \Lambda$ coincides with $\mu(u)$. We denote the automorphism of $M$ given by $$v \mapsto v + u\lambda(e,v) -e\overline{\varepsilon}\lambda(u,v) -e\overline{\varepsilon}x\lambda(e,v)$$ by $\tau(e,u,x)$, and refer to such automorphisms as \textit{orthogonal transvections}.
\end{defn}

\subsection{The algebraic complex and its connectivity.}
In this subsection, we will work over a ring $R$ together with a form parameter $(\varepsilon, \Lambda)$ with finite unitary stable rank ($\usr$)\footnote{We will henceforth suppress the involution $\bar{(-)}$ and the form parameter $(\varepsilon,\Lambda)$ from the notation of the unitary stable rank.}, as defined in \cite[Def. 6.3]{mirzaiivanderkallen}. In particular, the ring $R$ will be assumed to have finite stable rank ($\text{sr}$) \footnote{See \cite{stablerank} for a definition.} which is bounded above by the unitary stable rank associated to the form parameter in question.

\begin{defn}\label{the algebraic complex}
    Let $(\varepsilon,\Lambda)$ be a form parameter and $\M$ be an $(\varepsilon,\Lambda)$-quadratic module pair. Let $\Ka(\M)$ be the simplicial complex whose vertices are morphisms $h:\hyp\to \M$ of quadratic module pairs. A set $\{h_0,\cdots, h_p\}$ of vertices is a $p$-simplex if it corresponds to a map of quadratic module pairs $\oplus_{i=0}^ph_i:\hyp^{p+1}\to \M$.
\end{defn}

Recall that a simplicial complex is \textit{weakly Cohen--Macaulay of dimension $n$} if it is $(n-1)$-connected and the link of any $p$-simplex is $(n-p-2)$-connected (\cite[Def. 3.4]{MR2736166}).

\begin{teo}\label{main algebraic theorem}
    Let $(\varepsilon,\Lambda)$ be a form parameter and $\M$ be an $(\varepsilon,\Lambda)$-quadratic module pair. Then $\Ka(\M)$ is weakly Cohen--Macaulay of dimension $\lfloor\frac{g(\M) - \usr(R)-1}{2} \rfloor$. 
\end{teo}
Our proof of Theorem \ref{main algebraic theorem} is an adaptation of Friedrich's arguments in \cite[Sec. 3]{Friedrich2017}, which in turn builds upon the methods of \cite{mirzaiivanderkallen}: we introduce an appropriate poset of (marked) isotropic unimodular vectors and show that it is highly connected, and then use the Nerve Theorem \cite[Thm. 4.7]{mirzaiivanderkallen} to bootstrap this up to our desired statement Theorem \ref{main algebraic theorem}. We will flesh the details out in the remainder of this subsection. \\%I'll try to first write up all the arguments and only order them properly in the end.

The key algebraic ingredient in this flavor of proof is a transitivity result for the action of the automorphism group on isotropic $\lambda$-unimodular vectors, akin to \cite[Cor. 3.13]{Friedrich2017}. In our setting of quadratic module pairs, we will show:
\begin{lemma}\label{transitivity}
    Let $\M$ be a quadratic module pair such that $g(\M) \geq \usr(R) + 1$. Then the automorphism group of $\M$ acts transitively on the set of pairs $(v',v)$ of a marked isotropic $\lambda$-unimodular vector $v \in M$ and a vector $v' \in M'$ with $p_{\M}(v') = v$.
\end{lemma}
\begin{proof}
In light of Remark \ref{morphism from nondegenerate means split injective}, we can assume $\M = \hyp^{g(\M)} \oplus \hat\M$. Given a marked isotropic $\lambda$-unimodular vector $v \in M$ together with a lift $v' \in M'$, we will show that there exists an automorphism of $\M$ that maps $f_1 \in H^{g(\M)} \subseteq M$ to $v$, and the canonical lift $f_1' \in {(H^{g(\M)})}' \subseteq M'$ of $f_1$ to $v'$.

By \cite[Prop. 3.17]{Friedrich2017} and Remark \ref{easycite}, we can choose an automorphism $\phi$ of the quadratic module $M$ with the following properties:\begin{itemize}
    \item the map $\hat M \to H^{g(\M)}$ obtained by post-composing $\phi$ with the canonical projection $M \to H^{g(\M)}$ factors through $\langle f_1,...,f_{g(\M)} \rangle \subset H^{g(\M)}$, and the map $\hat M \to \hat M$ obtained by post-composing $\phi$ with the other canonical projection is the identity;
    \item the projection of $\phi(v)$ to $H^{g(\M)}$ is unimodular.
\end{itemize}
Examination of the proof of \cite[Prop. 3.17]{Friedrich2017} reveals that we can demand $\phi$ to possess the additional property that it restricts to the inclusion $\langle f_1,...,f_{g(\M)} \rangle \hookrightarrow H^{g(\M)} \hookrightarrow M$ on $\langle f_1,...,f_{g(\M)} \rangle$.
Let $\phi'$ be the automorphism of $M' = {(H^{g(\M)})}' \oplus \hat M'$ specified by the matrix \[
\bordermatrix{
    & {(H^{g(\M)})}' & \hat M' \cr
{(H^{g(\M)})}' & \text{id}   &  \alpha  \cr
\hat M' & 0   & \text{id}   \cr
}
\] where $\alpha \colon \hat M' \to {(H^{g(\M)})}'$ is the composite
\(\displaystyle
\hat M'
\xrightarrow{p_{\M}}
\hat M
\xrightarrow{\operatorname{pr}\circ\phi}
\langle f_1,\ldots,f_{g({\M})} \rangle
\cong {(H^{g(\M)})}'
\) (the last identification here is induced by $p_{\M}$). One easily checks that $\phi$ and $\phi'$ are compatible in the obvious sense, and they give rise to an automorphism $\Phi$ of $\M$. We therefore reduce to the case that the projection of $v$ to $H^{g(\M)}$ is unimodular.

We can choose a linear automorphism of $\langle f_1,...,f_{g(\M)} \rangle$ that sends $v|_{H^{g(\M)}}$ to $f_1$, by virtue of \cite [Prop. 2.6]{Friedrich2017} and the remark made just before loc.cit., since both vectors in question are unimodular. The functoriality of $\hyp(-)$ allows us to extend such a linear automorphism to an automorphism of $\hyp^{g(\M)}$. Extending by the identity on $\hat \M$ yields an automorphism $\Psi$ of $\M$; we can therefore reduce to the case that $v|_{H^{g(\M)}} = f_1$.

Let $u \coloneq v - f_1$; note that $u \in \hat M$ and is isotropic. The image of $v$ under the orthogonal transvection $\tau(-e_1,u,0)$ is $v - u = f_1$. One checks that the automorphism of $M'$ specified by the matrix \[
\bordermatrix{
    & \langle f_1' \rangle & \langle f_2',...,f'_{g(\M)} \rangle \oplus \hat M' \cr
 \langle f_1' \rangle & \text{id}   &  0  \cr
\langle f_2',...,f'_{g(\M)} \rangle \oplus \hat M' & \beta   & \text{id}   \cr
}
\]where $\beta$ is the map given by $f_1' \mapsto f_1'-v'$, couples with $\tau(-e_1,u,0)$ to yield an automorphism of $\M$. This automorphism also carries $v'$ to $f_1'$, so we are done.
\end{proof}

We now deduce a cancellation result for hyperbolic summands in a quadratic module pair, analogously to that for quadratic modules (\cite[Prop. 5.13]{RandalWilliamsWahl2017}).

\begin{prop}\label{cancellation}
    Let $\M$ and $\N$ be quadratic module pairs such that $g(\M) \geq \usr(R)$. Suppose $\hyp \oplus \M \cong \hyp \oplus \N$. Then $\M$ and $\N$ are isomorphic.
\end{prop}
\begin{proof}
     We will show that there exists an automorphism of $\hyp \oplus \M$ that takes a given hyperbolic summand of $\hyp \oplus \M$ to the standard one; the proposition then follows by taking orthogonal complements. To that end, let us specify the given hyperbolic summand by vectors $x, y \in H \oplus M$ satisfying $\mu(x) = \mu(y) = 0, \lambda(x,x) = \lambda(y,y) =0$ and $\lambda(x,y) = 1$ together with a lift $y' \in H' \oplus M'$ of $y$. By Lemma \ref{transitivity}, there is an automorphism $\Phi$ of $\hyp \oplus \M$ that maps $(y',y)$ to $(f_1',f_1)$, where $f_1'$ and $f_1$ are defined in reference to the standard summand inclusion $\hyp \subset \hyp \oplus \M$. The image of $x$ under $\Phi$ can be written in the form $e_1 + p$, with $e_1 \in H \subset H \oplus M$ and $p = af_1 + m$ for some $a \in R$ and $m \in M$. Now let $\Psi$ be the automorphism of $\hyp \oplus \M$ given by the orthogonal transvection $\tau(-f_1\varepsilon, p,-a)$, and the linear automorphism of $H' \oplus M'$ specified by the matrix \[
\bordermatrix{
    & H' & M' \cr
 H' & \text{id}   &  \alpha  \cr
 M' & 0   & \text{id}   \cr
}
\]where $\alpha$ is the map $m' \mapsto f_1\overline \lambda(p,p_{\M}(m'))$, under the identification of $H'$ with $\langle f_1 \rangle$ via $p_{\M}$. It is readily verified that the composite automorphism $\Psi \circ \Phi$ maps the given hyperbolic summand to the standard one.
\end{proof}As an immediate consequence (see also \cite[Lemma 4.8]{Friedrich2017} for the analogous proof), we have:
\begin{cor}\label{stablewittequalwitt}
    Let $\M$ be a quadratic module pair with $\overline{g}(\M) \geq \usr(R)$. Then $g(\M) = \overline{g}(\M)$.
\end{cor}
Furthemore, we have:
\begin{cor}\label{cancelgenus}
    Suppose for quadratic module pairs $\N$ and $\M$ we have that $\N \oplus \hyp^k = \M$ and $g(\N) \geq \usr(R)$. Then $g(\M) - k = g(\N)$.
\end{cor}

In making our connectivity arguments, it will be more convenient to work with posets as opposed to simplicial complexes. To this end, we introduce notation and record some elementary notions, in line with \cite[Sec. 2]{vdkoriginal} and \cite[Sec. 1]{MR747219}. Given a set $X$, we will denote by $\mathcal{O}(X)$ the poset of non-empty sequences in $X$---the underlying set is the collection $\{(x_1,...,x_k)| k \geq 1, x_i \in X \text{ for } i \in \{1,...,k\}, x_i \neq x_j \text{ if } i \neq j\}$ and the ordering is given by refinement, as in \cite[Def. 2.3]{vdkoriginal}. We define the length of an element $x = (x_1,...,x_k) \in \mathcal{O}(X)$ to be $k$, and denote it by $|x|$. 
\begin{defn}\label{elementaryposet}Let $X$ be a set and $\mathcal{P}$ be a full subposet of $\mathcal O(X)$.\begin{enumerate}
    \item $\mathcal{P}$ satisfies the \textit{chain condition} if for any $v \in \mathcal{P}$ and $w \in \mathcal{O}(X)$ satisfying $w \leq v$, one has $w \in \mathcal{P}$.
    \item For an element $v = (v_1,...,v_k) \in \mathcal{P}$, we let $\mathcal{P}_v$ denote the full subposet of $\mathcal{P}$ consisting of those elements $(w_1,...,w_l)$ for which $(w_1,...,w_l,v_1,...,v_k) \in \mathcal{P}$.
\end{enumerate}
    
\end{defn}

Let $\M$ be a quadratic module pair. We denote by $\mathcal{IU}(M)$ the full subposet of $\mathcal{O}(M)$ consisting of isotropic $\lambda$-unimodular sequences, as defined in \cite[Sec. 3]{Friedrich2017}. For the convenience of the reader, we recall that an element $(x_1,...,x_k)$ of $\mathcal{O}(M)$ belongs to $\mathcal{IU}(M)$ if and only if the vectors $x_1,...,x_k$ span a direct summand of $M$, satisfy the relations $\mu(x_i) = 0$, $\lambda(x_i,x_j) = 0$ for all $i$ and $j$, and there exist vectors $y_1,...,y_k \in M$ such that $\lambda(x_i,y_j) = \delta_{ij}$. We set $\mathcal{IU}(\M) \subset \mathcal{O}(M' \times M) $ to be the full subposet on elements of the form $((v_1',v_1),...,(v'_k,v_k))$ for which $(v_1,...,v_k) \in \mathcal{IU}(M)$ and $p_{\M}(v_i') = v_i$ for all $i$. When $p_{\M}$ is injective, $\mathcal{IU}(\M)$ identifies with the poset of the marked isotropic $\lambda$-unimodular sequences -- that is, $\mathcal{IU}(\M) \cong \mathcal{IU}(M) \cap \mathcal{O}(p_\M(M'))$. We also recall the full subposet $\mathcal{HU}(M) \subset \mathcal{O}(M \times M)$ defined in \cite[Sec. 3]{Friedrich2017}. Its elements are sequences $((x_1,y_1),...,(x_k,y_k))$ such that $(x_1,...,x_k), (y_1,...,y_k) \in \mathcal{IU}(M)$ and $\lambda(x_i,y_j) = \delta_{ij}$. Such an element $((x_1,y_1),...,(x_k,y_k))$ corresponds to an embedding $\alpha \colon H^{k} \hookrightarrow M$, by setting $\alpha(e_i) = x_i$ and $\alpha(f_i) = y_i$. In our context of quadratic module pairs, we define the poset $\mathcal{HU}(\M)$ by the following pullback diagram: 

% https://q.uiver.app/#q=WzAsNCxbMCwwLCJcXG1hdGhjYWx7SFV9KFxcTSkiXSxbMiwwLCJcXG1hdGhjYWx7T30oTScpIl0sWzIsMiwiXFxtYXRoY2Fse099KE0pIl0sWzAsMiwiXFxtYXRoY2Fse0hVfShNKSJdLFsxLDIsIlxcbWF0aGNhbHtPfShwX1xcTSkiXSxbMywyLCJcXG1hdGhjYWx7T30oXFx0ZXh0e3ByfV8xKSIsMl0sWzAsMV0sWzAsM10sWzAsMiwiIiwxLHsic3R5bGUiOnsibmFtZSI6ImNvcm5lciJ9fV1d
\[\begin{tikzcd}
	{\mathcal{HU}(\M)} && {\overline{\mathcal{O}(M')}} \\
	\\
	{\mathcal{HU}(M)} && {\mathcal{O}(M)}
	\arrow[from=1-1, to=1-3]
	\arrow[from=1-1, to=3-1]
	\arrow["\lrcorner"{anchor=center, pos=0.125}, draw=none, from=1-1, to=3-3]
	\arrow[, from=1-3, to=3-3]
	\arrow["{\mathcal{O}(\text{pr}_2)}"', from=3-1, to=3-3]
\end{tikzcd}\] 
Here, $\overline{\mathcal{O}(M')}$ is the full subposet of ${\mathcal{O}(M')}$ consisting of all sequences $(m'_1,...,m'_k)$ such that the restriction of $p_{\M}$ to $\{m_1',...,m'_k\}$ is injective, and the right vertical map is induced by $p_\M$.

 We remark that when $p_\M$ is injective, $\mathcal{HU}(\M)$ identifies with the full subposet of $\mathcal{HU}(M)$ consisting of those elements $((x_1,y_1),...,(x_k,y_k))$ for which $(y_1,...,y_k) \in \mathcal{IU}(\M)$.
\begin{prop}\label{posettransitive}
    Let $\M$ be a quadratic module pair, and suppose that $k$ is an integer satisfying $1 \leq k \leq g(\M) - \usr(R)$. We have: \begin{enumerate}
        \item The automorphism group of $\M$ acts transitively on the set of sequences of length $k$ in $\mathcal{HU}(\M)$.
        \item The forgetful map $\mathcal{HU}(\M) \to \mathcal{IU}(\M)$ is surjective when restricted to the sets of length $k$ sequences on both sides. In particular, the automorphism group of $\M$ also acts transitively on the set of sequences of length $k$ in $\mathcal{IU}(\M)$.
    \end{enumerate}
\end{prop}
\begin{proof}
   The first statement follows from a repeated application of Proposition \ref{cancellation}, in light of Remark \ref{morphism from nondegenerate means split injective}. 

   For the second statement, consider $((v_1',v_1),...,(v'_k,v_k)) \in \mathcal{IU}(\M)$. By definition, there exists $w'_1 \in M$ such that $\lambda(v_1,w'_1) = 1$ and $\lambda(v_i,w'_1) = 0$ for $2 \leq i \leq k$. Now consider the quadratic submodule $\langle v_1,w'_1 \rangle$ of $M$ spanned by $v_1$ and $w_1'$. By inspection the span of $v_1$ is totally isotropic and equals its own orthogonal complement inside $\langle v_1,w_1' \rangle$. Invoking \cite[Lemma 2.8]{bakforms}, we deduce the existence of an element $w_1 \in M$ such that $(v_1,w_1) \in \mathcal{HU}(M)$ and $\langle v_1,w_1 \rangle = \langle v_1,w_1' \rangle$. Taking the orthogonal complement of this hyperbolic plane and repeating the argument as necessary, we can find $w_1,...,w_k$ such that $((v_1,w_1),...,(v_k,w_k)) \in \mathcal{HU}(M)$. Upon additionally remembering the $v'_i$, we obtain a lift of $((v_1',v_1),...,(v'_k,v_k))$ in $\mathcal{HU}(\M)$ as desired.
\end{proof}
\begin{lemma}\label{isouni}
    Let $\M$ be a quadratic module pair with $p_\M$ injective. Then $\mathcal{IU}(\M)$ is $(g(\M) - \usr(R)-1)$-connected.
\end{lemma}
\begin{proof}
    Since $p_\M$ is assumed injective, we will regard $M'$ as a submodule of $M$. By Remark \ref{morphism from nondegenerate means split injective}, we can assume that $\M = \hyp^{g(\M)} \oplus \hat \M$. In particular, this entails that $M = H^{g(\M)} \oplus \hat M$ and that $M' = \langle f_1,...,f_{g(\M)} \rangle \oplus (M' \cap \hat M)$.
    
    Put $P \coloneq M' \cap \hat M$. Let $N \coloneq M \oplus H$; we have inclusions of quadratic modules $H^{g(\M)} \oplus P \subset H^{g(\M)} \oplus P \oplus H \subset N$. Let $\mathcal{U}(N,\lambda) \subseteq \mathcal{O}(N)$ denote the subposet consisting of elements $(x_1,...,x_k)$ for which there exist vectors $y_1,...,y_k$ such that $\lambda(x_i,y_j) = \delta_{ij}$ for all $i$ and $j$. In view of Remark \ref{easycite}, we conclude from \cite[Thm. 3.16(a)]{Friedrich2017} that $\mathcal{O}(M') \cap \mathcal{U}(N,\lambda)$ is $(g(\M) - \usr(R) - 1)$-connected. Since $M' \subseteq M$ and $M$ is a direct summand of $N$, it follows immediately from inspecting the definitions that $\mathcal{O}(M') \cap \mathcal{U}(N,\lambda) = \mathcal{IU}(\M)$, and we are done.
\end{proof}
To leverage this imported connectivity result, we will need to examine how the posets $\mathcal{IU}(\M)$ and $\mathcal{HU}(\M)$ interact with one another combinatorially. With this in mind, analogously to \cite[Sec. 7]{mirzaiivanderkallen} and \cite[Sec. 3]{Friedrich2017}, we introduce another poset $\mathcal{MU}(\M)$ which we define to be the full subposet of $\mathcal{O}(M \times M)$ on elements $((x_1,y_1),...,(x_k,y_k))$ satisfying the following properties:\begin{itemize}
    \item $(y_1,...,y_k) \in \mathcal{IU}(\M)$
    \item for any $i$, if $x_i \neq 0$, then $\lambda(x_i,y_j) = \delta_{ij}$ for all $j$
    \item $\mu(x_i)$ and $\lambda(x_i,x_j)$ vanish for all $i$ and $j$
\end{itemize}
When $p_{\M}$ is injective, we have $\mathcal{IU}(\M) = \mathcal{MU}(\M) \cap \mathcal{O}(\{0\} \times M)$ and $\mathcal{HU}(\M) = \mathcal{MU}(\M) \cap \mathcal{O}((M-\{0\}) \times M)$.

To describe complements in these posets, we need some notation. Let $X$ and $\mathcal{P}$ be as in Definition \ref{elementaryposet}, and let $S$ be any set. We define the poset $\mathcal{P}\langle S \rangle$ to be the full subposet of $\mathcal{O}(X \times S)$ that consists of all elements of the form $((v_1,s_1),...,(v_k,s_k))$ for which $(v_1,...,v_k) \in \mathcal{P}$. 
\begin{prop}\label{copiedcombinatorics}
    Let $\M$ be a quadratic module pair with $p_{\M}$ injective. Let $(x,y) \coloneq ((x_1,y_1),...,(x_k,y_k)) \in \mathcal{HU}(\M)$, and let $\N$ be the orthogonal complement in $\M$ of the hyperbolic summand corresponding to $(x,y)$. We have:\begin{enumerate}
        \item $\mathcal{IU}(\M)_{(y_1,...,y_k)} \cong \mathcal{IU}(\N)\langle \langle y_1,...,y_k \rangle \rangle$
        \item $\mathcal{HU}(\M)_{(x,y)} \cong \mathcal{HU}(\N)$
        \item $\mathcal{HU}(\M) \cap \mathcal{MU}(\M)_{((0,y_1),...,(0,y_k))} \cong \mathcal{HU}(\N)\langle \langle y_1,...,y_k \rangle \times \langle y_1,...,y_k \rangle \rangle$
    \end{enumerate}
\end{prop}
\begin{proof}
    The proof of \cite[Lem. 3.22]{Friedrich2017} (which has an unnecessary genus restriction on the quadratic module) carries over verbatim.
\end{proof}

We now have the ingredients to prove a special case of Theorem \ref{main algebraic theorem} from which we will deduce the general statement.
\begin{prop}\label{copiedconnectivity}
    Let $\M$ be a quadratic module pair with $p_{\M}$ injective. Then $\mathcal{HU}(\M)$ is $\lfloor \frac{g(\M)- \usr(R)-3}{2}\rfloor$-connected.
\end{prop}
\begin{proof}
   The proof is completely analogous to that of \cite[Thm. 7.4]{mirzaiivanderkallen}. We induct on $g(\M)$; the claim is clearly true when $g(\M) \leq  \usr(R) + 1$. Put $l \coloneq \lfloor \frac{g(\M)- \usr(R)-3}{2}\rfloor$.

For $y = (y_1,...,y_k) \in \mathcal{IU}(\M)$, we set $\mathcal{HU}(\M)_y \coloneq \mathcal{HU}(\M)_{\leq g(\M) - \usr(R)-1} \cap \mathcal{MU}(\M)_{((0,y_1),...,(0,y_k))}$, and let $$\mathcal{X} \coloneq \bigcup_{y \in \mathcal{IU}(\M)} \mathcal{HU}(\M)_y$$ By Proposition \ref{posettransitive}.1, we see that $\mathcal{X} = \mathcal{HU}(\M)_{\leq g(\M) - \usr(R) - 1}$, and it therefore suffices to show that $\mathcal{X}$ is $l$-connected. According to \cite[Thm. 4.7]{mirzaiivanderkallen}, the conclusion will follow once we check the following points: \begin{enumerate}
    \item If $y \leq z$ in $\mathcal{IU}(\M)$, then $\mathcal{HU}(\M)_z \subseteq \mathcal{HU}(\M)_y$
    \item $\mathcal{IU}(\M)$, $\mathcal{X}$, and $\mathcal{HU}(\M)_y$ satisfy the chain condition for every $y \in \mathcal{IU}(\M)$
    \item $\mathcal{IU}(\M)$ is $l$-connected
    \item $\mathcal{HU}(\M)_y$ is $\text{min}\{l-1, l -|y|+1\}$-connected for every $y \in \mathcal{IU}(\M)$
    \item For every $(s,t) \in \mathcal{X}$, the full subposet of $\mathcal{IU}(\M)$ given by $\mathcal{A}_{(s,t)} \coloneq \{y \in \mathcal{IU}(\M)|(s,t) \in \mathcal{HU}(\M)_y\}$ is $(l -|(s,t)| + 1)$-connected
    \item For every $y \in \mathcal{IU}(\M)$ with $|y|=1$, there exists a full subposet $\mathcal{Y}_y \subset \mathcal{X}$ that is $l$-connected and contains $\mathcal{HU}(\M)_y$
\end{enumerate}

Points $1$ and $2$ are immediate from the definitions, and Point $3$ is implied by Lemma \ref{isouni}.

Let us turn to Point $4$. There is nothing to do when $|y| > g(\M) - \usr(R)$, so assume $|y| \leq g(\M) - \usr(R)$. Write $y = (y_1,...,y_k)$. By Proposition \ref{posettransitive}.2 there is an element of the form $(x,y) \in \mathcal{HU}(\M)$, and Proposition \ref{copiedcombinatorics}.3 thus yields that $\mathcal{HU}(\M)_y \cong \mathcal{HU}(\N)_{\leq g(\M) -\usr(R)-1}\langle \langle y_1,...,y_k \rangle \times \langle y_1,...,y_k \rangle \rangle$ for a quadratic module pair $\N$ such that $p_\N$ is injective and $g(\N) = g(\M)-|y|$, the last conclusion following from Corollary \ref{cancelgenus}. By induction and Proposition \ref{copiedcombinatorics}.2, we have that $\mathcal{HU}(\N)$ is $\lfloor \frac{g(\M) - \usr(R) -|y|-3}{2} \rfloor$-connected and for each $(s,t) \in \mathcal{HU}(\N)$, the poset $\mathcal{HU}(\N)_{(s,t)}$ is $\lfloor \frac{g(\M) - \usr(R) - |y| - |(s,t)|-3}{2} \rfloor$-connected. By \cite[Lem. 4.1]{mirzaiivanderkallen}, we deduce that $\mathcal{HU}(\N)\langle \langle y_1,...,y_k \rangle \times \langle y_1,...,y_k \rangle \rangle$ is $\lfloor \frac{g(\M) - \usr(R) -|y|-3}{2} \rfloor$-connected, and this verifies Point $4$.

For a given $(s,t) \in \mathcal{X}$, denote by $\N$ the orthogonal complement of the embedding $\hyp^{|(s,t)|} \hookrightarrow \M$ determined by $(s,t)$. Corollary \ref{cancelgenus} informs us that $g(\N) = g(\M) - |(s,t)|$. The canonical inclusion $\mathcal{A}_{(s,t)} \hookrightarrow \mathcal{IU}(\M)$ factors through $\mathcal{IU}(\N)$, and one readily verifies from the definitions that this map is an isomorphism \footnote{We remark that the analogous identification in the proof of \cite[Thm. 7.4]{mirzaiivanderkallen} is incorrect, but does not affect the proof.}. Hence $\mathcal{A}_{(s,t)}$ is $(g(\M) - \usr(R) - |(s,t)|-1)$-connected, which implies Point $5$.

Lastly, given $y = (y_1) \in \mathcal{IU}(\M)$, we may find an element $((x_1,y_1)) \in \mathcal{HU}(\M)$ by Proposition \ref{posettransitive}.2. Let $\mathcal{C}_y$ be the contractible subposet of $\mathcal{HU}(\M)$ consisting precisely of those sequences with first entry equal to $((x_1,y_1))$. Put $\mathcal{Y}'_y \coloneq \mathcal{C}_y \cup \mathcal{HU}(\M)_{(x,y)}$, and $\mathcal{Y}_y \coloneq \mathcal{Y}'_{y, \leq{g(\M) - \usr(R)-1}} \cup \mathcal{HU}(\M)_y$. It follows exactly as in the proof of \cite[Thm. 7.4]{mirzaiivanderkallen} that $\mathcal{Y}_y$ is $l$-connected, and this establishes Point $6$.
\end{proof}
Before reading the proof of Theorem \ref{main algebraic theorem}, we suggest that the reader acquaint themselves with the notation and the elementary observations made in the first paragraph of \ref{justtocite}.
\begin{proof}[Proof of Theorem \ref{main algebraic theorem}]
    First suppose that $p_{\M}$ is injective. Let $W(\M)$ be the semi-simplicial set of all ordered simplices of the simplicial complex $\Ka(\M)$; its poset of simplices identifies with $\mathcal{HU}(\M)$. It also arises as the construction $W_0(\M,\hyp)$ of \cite[Def. 2.1]{RandalWilliamsWahl2017} from the category $U\text{QModPair}_R$. Thus Proposition \ref{copiedconnectivity} and \cite[Thm. 2.10]{RandalWilliamsWahl2017} imply that $\Ka(\M)$ is $(\lfloor\frac{g(\M) - \usr(R)-1}{2} \rfloor - 1)$-connected. Moreover, \cite[Cor. 2.13]{RandalWilliamsWahl2017} now also yields that $\Ka(\M)$ is weakly Cohen--Macaulay of dimension $\lfloor\frac{g(\M) - \usr(R)-1}{2} \rfloor$. 

    We now treat the general case. Let $\N$ be the quadratic module pair specified by $N \coloneq M$, $N' \coloneq p_{\M}(M')$, and $p_\N$ the inclusion $p_{\M}(M') \hookrightarrow M$. There is an evident map of pairs $\M \to \N$ which induces a map of simplicial complexes $\Pi:\Ka(\M) \to \Ka(\N)$. By construction $\Pi$ is surjective, and injective on individual simplices. Moreover, $p+1$ vertices in $\Ka(\M)$ form a $p$-simplex if and only if their images under $\Pi$ form a $p$-simplex in $\Ka(\N)$. Therefore $\Pi$ exhibits $\Ka(\M)$ as a complete join complex over $\Ka(\N)$ in the sense of \cite[Def. 3.2]{MR2736166}. Since $\Ka(\N)$ is weakly Cohen--Macaulay of dimension $\lfloor\frac{g(\M) - \usr(R)-1}{2} \rfloor$, the theorem now follows immediately from \cite[Prop. 3.5]{MR2736166}.  
\end{proof}
%use Nina's result to deduce connectivity for our complex
%need to prove that complexes are locally weakly Cohen--Macauley of certain dimension, maybe also using Nina's results

\subsection{Homological stability for automorphism groups of quadratic module pairs.}\label{justtocite}

 Let $U\text{QModPair}_R$ be the symmetric monoidal category obtained from the maximal subgroupoid of $(\text{QModPair}_R, \oplus)$ via Quillen's construction, as explained in \cite[Sec. 1.1]{RandalWilliamsWahl2017}. The maximal subgroupoid of $U\text{QModPair}_R$ identifies with that of $\text{QModPair}_R$ by \cite[Prop. 1.7]{RandalWilliamsWahl2017}. By \cite[Thm. 1.10(a)]{RandalWilliamsWahl2017} and Proposition \ref{cancellation}, $U\text{QModPair}_R$ is locally homogeneous in the sense of loc.cit. at $(\M,\hyp)$ if $g(\M) \geq \usr(R) +1$. 
 
 For a quadratic module pair $\M$, we write $\text{Aut}(\M)$ for its group of automorphisms, and $\text{Aut}(\M)'$ for its commutator subgroup. Combining Theorem \ref{main algebraic theorem} with \cite[Thms. 3.1, 3.4 and 4.20]{RandalWilliamsWahl2017}, we deduce the following homological stability result, analogous to \cite[Thm. 3.25]{Friedrich2017}:
\begin{teo}\label{alghomstab}
    Let $\M$ be a quadratic module pair with $g(\M) \geq \usr(R)+1$. Let $F$ be an abelian-group-valued coefficient system on $U\textup{QModPair}_R$ of finite degree $r$ at $0$ in the sense of \textup{\cite[Def. 4.10]{RandalWilliamsWahl2017}}. Let $s \coloneq g(\M) - \usr(R)$. We have that the map $$\H_k(\textup{Aut}(\M), F(\M)) \to \H_k(\textup{Aut}(\M \oplus \hyp),F(\M \oplus \hyp))$$ 
    \begin{itemize}
        \item is an epimorphism if $k \leq \frac{s-1}{2}$ and an isomorphism if $k \leq \frac{s-2}{2}$, if $F$ is constant;
        \item is an epimorphism if $k \leq \frac{s-r-1}{2}$ and an isomorphism if $k \leq \frac{s-r-3}{2}$, if $F$ is split;
        \item is an epimorphism if $k \leq \frac{s-1}{2}-r$ and an isomorphism if $k \leq \frac{s-3}{2} - r$.
    \end{itemize}
Further, the map $$\H_k(\textup{Aut}(\M)', F(\M)) \to \H_k(\textup{Aut}(\M \oplus \hyp)',F(\M \oplus \hyp))$$ 
\begin{itemize}
        \item is an epimorphism if $k \leq \frac{s-1}{3}$ and an isomorphism if $k \leq \frac{s-3}{3}$, if $F$ is constant;
        \item is an epimorphism if $k \leq \frac{s-2r-1}{3}$ and an isomorphism if $k \leq \frac{s-2r-4}{3}$, if $F$ is split;
        \item is an epimorphism if $k \leq \frac{s-1}{3}-r$ and an isomorphism if $k \leq \frac{s-4}{3} - r$.
    \end{itemize}
\end{teo}
It is natural to ask what the sequence of automorphism groups $\{\text{Aut}(\M \oplus \hyp^{n})\}_n$ stabilises to in homology. In the case that $\M = 0$, we have the following result:
\begin{cor}\label{cor on stable alg}
    The restriction map $ \Aut(\hyp^n) \to \GL((H')^n)$ induces an isomorphism after applying $\H_k(-)$ if $k \leq \frac{n-\usr(R)-2}{2}$. In particular, for such $k$ there is an isomorphism $\H_k(\Aut(\hyp^n)) \cong \H_k(\mathcal{K}(R)_0)$, where $\mathcal{K}(R)_0$ denotes the zero component of the (connective) algebraic $K$-theory space of $R$.
\end{cor}
We present two proofs, the first of which assumes familiarity with the framework of hermitian $K$-theory for Poincar\'e $\infty$-categories laid out in \cite{hermitianktheory1,hermitianktheory2}.
\begin{proof}[First proof]
    Let $\mathcal{C} \coloneq \D^{\text{perf}}(R)$ denote the perfect derived category of $R$. Recall that there is an exhaustive weight structure on $\mathcal{C}$ where the connective and coconnective objects are those that can be presented by chain complexes concentrated in non-negative and non-positive degrees, respectively (\cite[Ex. 3.1.3(1)]{hebestreitsteimle}). We will refer to this as the standard weight structure on $\mathcal{C}$.
    
     Consider the category $\text{Ar}(\mathcal{C}) \coloneq \text{Fun}(\Delta^1,\mathcal{C})$. Let us declare that an object $f \colon X \to Y \in \text{Ar}(\mathcal{C})$ is connective if $X$ and $Y$ are connective with respect to the standard weight structure on $\mathcal{C}$, and coconnective if $X$, $Y$, and $\text{cofib}(f)$ are coconnective with respect to the standard weight structure on $\mathcal{C}$. We assert that this stipulation defines an exhaustive weight structure on $\text{Ar}(\mathcal{C})$. Indeed, it is clear that connective and coconnective objects are closed under retracts. If $f \colon X \to Y$ and $g \colon X' \to Y'$ are objects in $\text{Ar}(\mathcal{C})$, there is a pullback square of mapping spectra % https://q.uiver.app/#q=WzAsNCxbMCwwLCJcXHRleHR7aG9tfV97XFx0ZXh0e0FyfShcXG1hdGhjYWx7Q30pfShmLGcpIl0sWzEsMCwiXFx0ZXh0e2hvbX1fe1xcbWF0aGNhbHtDfX0oWSxZJykiXSxbMCwxLCJcXHRleHR7aG9tfV97XFxtYXRoY2Fse0N9fShYLFgnKSJdLFsxLDEsIlxcdGV4dHtob219X3tcXG1hdGhjYWx7Q319KFgsWScpIl0sWzAsMl0sWzIsMywiLSBcXGNpcmMgZyIsMl0sWzEsMywiZiBcXGNpcmMtIl0sWzAsMV0sWzAsMywiIiwxLHsic3R5bGUiOnsibmFtZSI6ImNvcm5lciJ9fV1d
\[\begin{tikzcd}
	{\text{hom}_{\text{Ar}(\mathcal{C})}(f,g)} & {\text{hom}_{\mathcal{C}}(Y,Y')} \\
	{\text{hom}_{\mathcal{C}}(X,X')} & {\text{hom}_{\mathcal{C}}(X,Y')}
	\arrow[from=1-1, to=1-2]
	\arrow[from=1-1, to=2-1]
	\arrow["\lrcorner"{anchor=center, pos=0.125}, draw=none, from=1-1, to=2-2]
	\arrow["{- \circ f}", from=1-2, to=2-2]
	\arrow["{g \circ -}"', from=2-1, to=2-2]
\end{tikzcd}\]
In particular, if $f$ is coconnective and $g$ is connective, all but possibly the top left entry in the square above are connective spectra. Further, the right vertical map is a surjection on $\pi_0$ since its cofiber is $\text{hom}_{\mathcal{C}}(\text{fib}(f),Y')$, which is $1$-connective because $\text{fib}(f)$ is $(-1)$-coconnective. Therefore ${\text{hom}_{\text{Ar}(\mathcal{C})}(f,g)}$ is also connective. To check that we have a weight structure, it only remains now to verify the factorization axiom. To that end, let $f \colon X \to Y$ be an object of $\text{Ar}(\mathcal{C})$. We may model $f$ as a map of chain complexes, which we will abusively also denote by the same notation. For a chain complex $C$ of $R$-modules and an integer $n$, we write $C_{\leq n}$ and $C_{\geq n}$ for the ``stupid'' coconnective and connective $n$-truncations of $C$, respectively. Let $f_{\leq 0} \in \text{Ar}(\mathcal{C})$ be modelled by the chain complex map $X_{\leq 0} \to Y_{\leq 0} \oplus (X_{\leq 0})_{\geq 0}$ where the component maps $X_{\leq 0} \to Y_{\leq 0}$ and $X_{\leq 0} \to (X_{\leq 0})_{\geq 0}$ are induced by $f$ and the canonical projection map, respectively. A straightforward check reveals that the arrow $f_{\leq 0}$ is coconnective. The canonical maps $X_{\leq 0} \to X$ and $Y_{\leq 0} \to Y$ together with the zero map $(X_{\leq 0})_{\geq 0} \to Y$ induce a map of arrows $f_{\leq 0} \to f$. We let $f_{\geq 0}$ be the cofiber of this map in $\text{Ar}(\mathcal{C})$. The source and target of $f_{\geq 0}$ identify with $X_{\geq 1}$ and $Y_{\geq 1} \oplus \Sigma ((X_{\leq 0})_{\geq 0})$ respectively, so $f_{\geq 0}$ is connective. This establishes the existence of a weight structure with the desired (co)connectives, which is easily seen to be exhaustive since every object of $\text{Ar}(\mathcal{C})$ can be modelled by a morphism of bounded chain complexes. For a map $f \colon P \to Q$ of projective modules, the chain complex $\text{cofib}(f)$ is modelled by the mapping cone of $f$; using this, it is easy to see that the heart of this weight structure identifies with the additive $1$-category of split injections of projective $R$-modules. 

The form parameter $(\epsilon, \Lambda)$ gives rise to a genuine quadratic Poincar\'e structure $\Qoppa$ on $\mathcal{C}$ (see the discussion around \cite[Def. 4.2.26]{hermitianktheory1}). This induces the metabolic Poincar\'e structure $\Qoppa_{\text{met}}$ on $\text{Ar}(\mathcal{C})$ (see \cite[Def. 2.3.5]{hermitianktheory1}), and we will refer to this Poincar\'e category simply by $\text{Met}(\mathcal{C})$. Let $f \colon X \to Y$ be an arrow in the heart of the weight structure just constructed. We have $\Qoppa_{\text{met}}(f) = \text{fib}(\Qoppa(f) \colon \Qoppa(Y) \to \Qoppa(X))$. By definition of the genuine Poincar\'e structure $\Qoppa$, we have that $\Qoppa(X)$ and $\Qoppa(Y)$ are the respective discrete $R$-modules of quadratic modules on $X$ and $Y$. Since $f$ is a split injection, $\Qoppa(f)$ is surjective; it follows that $\Qoppa_{\text{met}}(f)$ is connective. The duality $\D_{\text{met}}$ on $\text{Met}(\mathcal{C})$ sends $f$ to the arrow $\text{fib}(-\circ f:\text{hom}_{\mathcal{C}}(Y,R) \xrightarrow{} \text{hom}_{\mathcal{C}}(X,R)) \to \text{hom}_{\mathcal{C}}(Y,R)$. Note that the mapping spectra $\text{hom}_{\mathcal{C}}(Y,R)$ and $\text{hom}_{\mathcal{C}}(X,R)$ are discrete, and $-\circ f:\text{hom}_{\mathcal{C}}(Y,R) \xrightarrow{} \text{hom}_{\mathcal{C}}(X,R)$ is a split surjection. It easily follows now that $\D_{\text{met}}(f)$ lies in the heart of the weight structure.

We may now invoke \cite[Thm. B]{hebestreitsteimle} which has the following implication for us. Write $(-)^{\text{grp}}$ for the group completion functor and $\text{Pn}(-)$ for the space of Poincar\'e objects of a Poincar\'e category. Let $\text{Pn}^{\text{ht}}(\text{Met}(\mathcal{C}))$ be the full subspace of $\text{Pn}(\text{Met}(\mathcal{C}))$ spanned by those Poincar\'e objects with underlying arrow in the heart of the weight structure. Then the canonical composite \begin{equation}
\text{Pn}^{\text{ht}}(\text{Met}(\mathcal{C}))^{\text{grp}}
\to
\text{Pn}(\text{Met}(\mathcal{C}))^{\text{grp}}
\to
\mathcal{GW}(\text{Met}(\mathcal{C}))
\label{eq:composition}
\end{equation} is an equivalence, where $\mathcal{GW}(-)$ denotes the space-valued Grothendieck--Witt theory functor. 

Let $\text{Hyp}(\mathcal{C})$ be the hyperbolic Poincar\'e category on $\mathcal{C}$ (\cite[Def. 2.2.2]{hermitianktheory1}); its underlying category is $\mathcal{C} \times \mathcal{C}^{\text{op}}$. We denote by $\text{lag}$ the Poincar\'e functor $\text{Met}(\mathcal{C}) \to \text{Hyp}(\mathcal{C})$ constructed in \cite[Constr. 2.3.8]{hermitianktheory1}. We may now extend (\ref{eq:composition}) to the following commutative diagram, whose constituents we describe thereafter:
% https://q.uiver.app/#q=WzAsOSxbMCwwLCJcXHRleHR7UG59XntcXHRleHR7aHR9fShcXHRleHR7TWV0fShcXG1hdGhjYWx7Q30pKV57XFx0ZXh0e2dycH19Il0sWzIsMCwiXFx0ZXh0e1BufShcXHRleHR7TWV0fShcXG1hdGhjYWx7Q30pKV57XFx0ZXh0e2dycH19Il0sWzQsMCwiXFxtYXRoY2Fse0dXfShcXHRleHR7TWV0fShcXG1hdGhjYWx7Q30pKSJdLFswLDEsIlxcbWF0aGNhbHtBfV57XFx0ZXh0e2dycH19Il0sWzIsMSwiXFx0ZXh0e1BufShcXHRleHR7SHlwfShcXG1hdGhjYWx7Q30pKV57XFx0ZXh0e2dycH19Il0sWzQsMSwiXFxtYXRoY2Fse0dXfShcXHRleHR7SHlwfShcXG1hdGhjYWx7Q30pKSJdLFswLDIsIlxcbWF0aGNhbHtCfV57XFx0ZXh0e2dycH19Il0sWzIsMiwiKFxcbWF0aGNhbHtDfV57XFxzaW1lcX0pXntcXHRleHR7Z3JwfX0iXSxbNCwyLCJcXG1hdGhjYWx7S30oXFxtYXRoY2Fse0N9KSJdLFswLDFdLFsxLDJdLFszLDRdLFs0LDVdLFs2LDddLFs3LDhdLFs1LDhdLFs0LDddLFszLDZdLFswLDNdLFsxLDRdLFsyLDVdXQ==
\[\begin{tikzcd}
	{\text{Pn}^{\text{ht}}(\text{Met}(\mathcal{C}))^{\text{grp}}} && {\text{Pn}(\text{Met}(\mathcal{C}))^{\text{grp}}} && {\mathcal{GW}(\text{Met}(\mathcal{C}))} \\
	{\mathcal{A}^{\text{grp}}} && {\text{Pn}(\text{Hyp}(\mathcal{C}))^{\text{grp}}} && {\mathcal{GW}(\text{Hyp}(\mathcal{C}))} \\
	{\mathcal{B}^{\text{grp}}} && {(\mathcal{C}^{\simeq})^{\text{grp}}} && {\mathcal{K}(\mathcal{C})}
	\arrow[from=1-1, to=1-3]
	\arrow[from=1-1, to=2-1]
	\arrow[from=1-3, to=1-5]
	\arrow[from=1-3, to=2-3]
	\arrow[from=1-5, to=2-5]
	\arrow[from=2-1, to=2-3]
	\arrow[from=2-1, to=3-1]
	\arrow[from=2-3, to=2-5]
	\arrow[from=2-3, to=3-3]
	\arrow[from=2-5, to=3-5]
	\arrow[from=3-1, to=3-3]
	\arrow[from=3-3, to=3-5]
\end{tikzcd}\]

The top right square is induced by the Poincar\'e functor $\text{lag}$ and the natural transformation $\text{Pn}(-)^{\text{grp}} \to \mathcal{GW}(-)$. In particular, the right vertical map therein is an equivalence by \cite[Cor. 4.3.1]{hermitianktheory2}. The space $\mathcal{A}$ is the full subspace of $\text{Pn}(\text{Hyp}(\mathcal{C}))$ spanned by Poincar\'e objects whose underlying objects in $\mathcal{C} \times \mathcal{C}^{\text{op}}$ are discrete. The top left square is also obtained by the Poincar\'e functor $\text{lag}$, which is justified since $\text{lag}$ sends a split injection of discrete $R$-modules to a $2$-tuple of discrete $R$-modules in $\mathcal{C} \times \mathcal{C}^{\text{op}}$. We let $\mathcal{B}$ be the core of the heart of the standard weight structure on $\mathcal{C}$, i.e., the core of the $1$-category of discrete projective $R$-modules. The bottom middle vertical map is obtained from the equivalence $\text{Pn}(\text{Hyp}(\mathcal{C})) \simeq \mathcal{C}$ of \cite[Prop. 2.2.5]{hermitianktheory1}, which sends a Poincar\'e object on $(X,Y)$ to $X \in \mathcal{C}^{\simeq}$. The bottom left square is obtained by restricting this equivalence to an equivalence $\mathcal{A} \simeq \mathcal{B}$. Lastly, the map $(\mathcal{C}^{\simeq})^{\text{grp}}
\to
\mathcal{K}(\mathcal{C})$ is the canonical comparison map, and the map $\mathcal{GW}(\text{Hyp}(\mathcal{C})) \to \mathcal{K}(\mathcal{C})$ is the equivalence produced by the proof of \cite[Cor. 4.3.1]{hermitianktheory2}. Obtaining a natural filler for the bottom right square is a matter of unwinding definitions of all the maps involved and using that the $Q$-construction commutes with $\text{Hyp}(-)$ (\cite [Ex. 2.3.3]{hermitianktheory2}).

Since the bottom composite is an equivalence by the resolution theorem (\cite[Cor. 8.1.3]{hebestreitsteimle}), the left composite $\text{Pn}^{\text{ht}}(\text{Met}(\mathcal{C}))^{\text{grp}} \to \mathcal{B}^{\text{grp}}$ is an equivalence. Unwinding definitions, we see that $\text{Pn}^{\text{ht}}(\text{Met}(\mathcal{C}))$ identifies with the essential image inside $\text{QModPair}_R^{\simeq}$ of the hyperbolic functor restricted to projective modules, and the map $\text{Pn}^{\text{ht}}(\text{Met}(\mathcal{C})) \to \mathcal{B}$ is given by $\hyp(M) \mapsto M^{*}$. Since $\hyp$ is cofinal in $\text{Pn}^{\text{ht}}(\text{Met}(\mathcal{C}))$ and $R^{*}$ is cofinal in $\mathcal{B}$, we obtain from the group completion theorem that the map $\text{colim}_n \H_k(\text{Aut}(\hyp^n)) \to \text{colim}_n \H_k(\GL((H')^n))$ is an isomorphism. The corollary now follows from Theorem \ref{alghomstab} and homological stability for general linear groups (which holds in a better range than the bound of Theorem \ref{alghomstab}) as stated in \cite[Thm. 4.11]{vdkoriginal}.
\end{proof}
The second proof is more direct and uses results on polynomial functors.
\begin{proof}[Second proof]
    For $n \geq 0$, consider the short exact sequence of groups % https://q.uiver.app/#q=WzAsNSxbMCwwLCIxIl0sWzEsMCwiQV9uIl0sWzIsMCwiXFx0ZXh0e0F1dH0oXFxoeXBee259KSJdLFszLDAsIkdMKChIJylebikiXSxbNCwwLCIxIl0sWzAsMV0sWzEsMiwiXFxhbHBoYV9uIl0sWzIsM10sWzMsNF1d
\[\begin{tikzcd}
	1 & {A_n} & {\text{Aut}(\hyp^{n})} & {\GL((H')^n)} & 1
	\arrow[from=1-1, to=1-2]
	\arrow["{\alpha_n}", from=1-2, to=1-3]
	\arrow[from=1-3, to=1-4]
	\arrow[from=1-4, to=1-5]
\end{tikzcd}\] The group $A_n$ identifies with a subgroup of $\text{Hom}_R(((H^n)')^*,(H^n)')$, under which $\alpha_n$ can be described as sending a map $f$ to the automorphism\[
\bordermatrix{
    & {(H^{n})}' & ((H^{n})')^{*} \cr
 {(H^{n})}' & \text{id}   &  f  \cr
 ((H^{n})')^{*} & 0   & \text{id}   \cr
}
\] This exact sequence gives rise to the strongly convergent Lyndon--Hochschild--Serre spectral sequence 
\begin{equation}
\H_p(\GL((H')^n);\H_q(A_n)) \implies \H_{p+q}(\text{Aut}(\hyp^n))
\tag{$\mathcal{S}_n$}
\end{equation}
It is well known (see \cite[Thm. 20.4]{eilenbergmaclane}) that the functor $\H_q(-)$ from abelian groups to abelian groups is strong polynomial of degree at most $q$, in the sense of \cite[Def. 3.20]{polynomialfunctors}. One checks that the assignment $(H^n)^{'} \mapsto A_n$ determines a quadratic functor from the category of finitely generated free $R$-modules to abelian groups. Set $\GL_{\infty} \coloneq \mathrm{colim}_n \GL((H')^n)$ and $\Aut_{\infty}(\hyp) \coloneq \colim_n\Aut(\hyp^n)$. Then one has a strongly convergent spectral sequence $$E^2_{p,q} = \H_p(\GL_{\infty}; \text{colim}_{n} \H_q(A_n)) \implies \H_{p+q}(\text{Aut}_{\infty}(\hyp))$$ Appealing to \cite[Thm. F.3]{polynomialfunctors}, we find that $E^2_{p,q} = 0$ when $q > 0$ in light of our previous observations. The corollary now follows as in the previous proof from Theorem \ref{alghomstab} and homological stability for general linear groups.
\end{proof}  
\section{Topology}

We start by recalling some definitions from \cite[Section 2]{joaoTriads}. A \textit{pair of spaces} $(B,B')$ is a map of spaces $B'\to B$. A \textit{map of pairs of spaces} $f:(A,A')\to (B,B')$ is the data of maps $f|_A:A\to B$ and $f|_{A'}:A'\to B'$ making the obvious square commute strictly.

\begin{nota}\label{notation for triads}
    We import the following notation from loc.cit.
    \begin{enumerate}
        \item $\RR^{k}_+\subset \RR^k$ consists of those tuples $(x_1,\cdots, x_k)$ where $x_1\geq 0$, and $\partial \RR^k_+$ is its boundary, i.e. those tuples where $x_1=0$.
        \item Let $D^k_+\subset \RR^k_+$ be the subset of those tuples $x=(x_1,\cdots, x_k)$ such that $||x||\leq 1$. Let $\partial_0 D^k_+$ be the subset of $D^k_+$ of those points where $x_1=0$ and $\partial_1 D^k_+$ of those points with norm $1$. Let $\partial_{01}D^k_+$ be the intersection $\partial_0 D^k_+\cap \partial_1D^k_+.$
        \item Given any functorial binary operation $\div$ in spaces (such as $\div=\sqcup, \vee,\times,$ and so on), the notation $(A,A')\div (B,B')$ will always mean the pair $(A\div B,A'\div B')$, whenever the latter makes sense.
        \item When considering pairs of spaces, we will always regard a space $X$ as the pair $(X,X)$. For example, $X\times (A,A')$ will always denote $(X,X)\times (A,A').$
    \end{enumerate}
\end{nota}

\subsection{Triads.}\label{triads section}

Let $d\geq 0$ be an integer. Recall that a compact $d$-dimensional \textit{manifold triad} is the data of a $d$-dimensional compact smooth manifold $N$ together with a decomposition $\partial N=\hb N\cup \vb N$ where $\hb N$ and $\vb N$ are compact codimension $0$ submanifolds such that $\hvb N\coloneqq \hb N\cap \vb N=\partial(\hb N)=\partial(\vb N).$ Denote by $N^\circ$ the (possibly non-compact) manifold with boundary given by $N\backslash \vb N$ and by $\hb N^\circ$ the manifold $\hb N\backslash \hvb N$. We see this manifold as a triad with $\vb N^{\circ}\coloneqq \emptyset.$
%define triads, immersions, and embeddings of triads

We recall the definition of a \textit{collared bundle map} of \textit{collared vector bundle pairs} from \cite[Section 2.2]{joaoTriads}. A \textit{vector bundle pair} is a map of pairs of spaces $p:(E,E')\to (B,B')$ such that both $E \to B$ and $E' \to B'$ are vector bundles, and that $E' \to E$ is a bundle map between $p|_{E'}$ and $p|_E$. A \textit{collared vector bundle pair} is the data of a vector bundle pair $p$ together with a fiberwise isomorphism (i.e. a \textit{collar}) $c:p|_{E'}\oplus \underline{\RR}\to p|_E$ over $B'\to B$ extending the bundle map between $p|_{E'}$ and $p|_E$, where $\smash{\underline{\RR}}$ is the trivial rank one bundle. A \textit{bundle map of vector bundle pairs} $f:(E,E')\to (F,F')$ between vector bundle pairs $p:(E,E')\to (B,B')$ and $q:(F,F')\to (C,C')$ is the data of bundle maps (in particular, fiberwise injective) $f|_E:p|_E\to q|_F$ and $f|_{E'}:p|_{E'}\to q|_{F'}$ making the obvious diagram commute. A \textit{collared bundle map of collared vector bundle pairs} is a bundle map of the underlying vector bundle pairs which is compatible with the collars, in the sense that the obvious diagram relating $f|_{E'}\oplus \smash{\underline{\RR}}$ and $f|_E$ using the collars commutes. 

\begin{convention}\label{collar convention}
    Given a triad $N$, the choice of an inwards-pointing vector field on $\hb N$ determines a collar on the vector bundle pair $(TN,T\hb N)\to (N,\hb N).$ From now onwards, every triad $N$ will implicitly carry an inwards-pointing vector field on $\hb N$. 
\end{convention}

Given two triads $N$ and $N'$, an \textit{embedding of pairs} $e:(N,\hb N)\to (N',\hb N')$ is an embedding $e:N\hookrightarrow N'$ such that $e^{-1}(\hb N')=\hb N$ (but may send $\vb N$ to the interior of $N'$), whose differential $\mathrm{D}e:(TN,T\hb N)\to (TN',T\hb N')$ is a collared bundle map.

Let $n\geq 3$ and recall that we have defined the triad $V_g\coloneqq (S^n\times D^{n+1})^{\natural g}$ where $\vb V_g$ is a fixed disc in $\partial V_g$ and $\hb V_g$ the complement of the interior of $\vb V_g.$ Given a triad $N$ of dimension $2n+1$, where $\hb N$ is path-connected, we define the \textit{genus} of $N$ as
\[g(N)\coloneqq \sup \{g\in \NN\mid\text{there exists an embedding of pairs } (V_g,\hb V_g)\hookrightarrow (N^\circ,\hb N^\circ)\}\]In analogy to the algebraic case, we define the \textit{stable genus} of $N$ as $\bar{g}(N)\coloneqq \sup \{g(N\natural V_k)-k~|~k\geq 0\}$ where $\natural$ denotes the triad connected sum as defined in \cite[Defn. 4.3.18]{joaoTriads} for triads $N$ such that $\hvb N\neq \emptyset$. 

\begin{rmk}\label{genus is finite}
Observe that $g(N)$ and $\bar{g}(N)$ are finite, since both values are bounded above by $\frac{1}{2}\mathrm{rk}(\H_n(\hb N;\ZZ)),$ which is finite by compactness of $\hb N.$
\end{rmk}

\subsection{The geometric complex.}\label{the geometric complex section} To define the geometric analogue of the simplicial complex of \cref{the algebraic complex}, we introduce the following slight modification of the triad $V_g$. We choose once and for all an embedding of pairs $\iota:(\{-1\}\times D^{2n}_+,\{-1\}\times \partial_0 D^{2n}_+)\hookrightarrow (\vb V_1,\hvb V_1)$, and denote by $H$ the manifold triad
\[(V_1\cup_\iota [-1,0]\times D^{2n}_+,\hb V_1\cup_\iota [-1,0]\times \partial_0D^{2n}_+, (\vb V_1\backslash \{-1\}\times (D^{2n}_+)^\circ)\cup_\iota ([-1,0]\times \partial_1 D^{2n}_+)\cup \{0\}\times D^{2n}_+) \]which is the analog of the construction with the same notation in \cite[231]{GRWI} (see also Fig.1 in loc.cit.). In fact, $\hb H$ recovers manifold $H$ of loc.cit.

\begin{convention}
Throughout this section, by an \textit{embedding of $H$ into a manifold triad $N$} we will always mean an embedding of pairs $\phi:(H,\hb H)\hookrightarrow (N,\hb N)$ with the additional assumption that $\phi^{-1}(\vb N)=\{0\}\times D^{2n}_+.$    
\end{convention}

We define the \textit{core} $C\subset H$ in the following way. Let $x_0\in S^n$ be a basepoint such that $(x_0,\pm x_0)\in S^n\times S^n=\partial V_1$ lies in the interior of $\hb V_1$. Let $S^n\vee D^{n+1}$ denote the pair $(S^n\times \{x_0\}\cup \{x_0\}\times D^{n+1},S^n\times \{x_0\}\cup \{x_0\}\times S^n)$ which we may suppose to be contained in $(V_1^\circ,\hb V_1^\circ)$. Choose an embedded path $\gamma$ in $\hb H$ from $(x_0,-x_0)$ to $(0,0)\in [-1,0]\times \partial_0 D^{2n}_+$ whose interior does not intersect $S^n\vee D^{n+1}$, and whose image agrees with $[-1,0]\times \{0\}$ inside $[-1,0]\times D^{2n}_+$, and let $C$ denote the pair 
\[(S^n\vee D^{n+1})\cup \im(\gamma)\cup (\{0\}\times D^{2n}_+,\{0\}\times \partial_0 D^{2n}_+) \]The following definition is our analog of \cite[Defn. 5.1]{GRWI}.
\begin{defn}\label{the geometric complexes}
    Let $N$ be a compact manifold triad, equipped with the germ of an embedding of pairs $c:(-\delta,0]\times (\RR^{2n}_+,\partial \RR^{2n}_+)\hookrightarrow (N,\hb N)$ such that $c^{-1}(\vb N)=\{0\}\times \RR^{2n}_+.$ By \textit{germ}, we mean that two embeddings $c$ and $c'$ define the same germ if they agree after restricting to a smaller $\delta.$ 
    \begin{enumerate}[label=(\roman*)]
        \item Let $\K_0(N)=\K_0(N,c)$ be the set of pairs $(t,\phi)$, where $t\in \RR$ and $\phi:(H,\hb H)\hookrightarrow (N,\hb N)$ is an embedding of pairs whose restriction to $(-1,0]\times D^{2n}_+$ satisfies that there exists an $\epsilon\in (0,\delta)$ such that 
        \[\phi(s,x)=c(s,x+te_2)\]for all $s\in (-\epsilon,0]$ and all $x\in D^{2n}_+$. Here, $e_2\in \RR^{2n}_+$ denotes the second basis vector\footnote{The discrepancy here with \cite[Defn. 5.1]{GRWI} stems from the fact that the first coordinate of $\RR^{2n}_+$ is the one assumed to be non-negative.}.
        \item Let $\K_p(N)\subset (\K_0(N))^{p+1}$ consist of those tuples $((t_0,\phi_0),\cdots,(t_p,\phi_p))$ satisfying $t_0<\cdots < t_p$ and the embeddings $\phi_i$ have pairwise disjoint cores, i.e. the sets $\phi_i(C)$ are pairwise disjoint.
        \item We topologize $\K_p(N)$ as a subspace of $(\RR\times \Emb((H,\hb H),(N,\hb N)))^{p+1}$, where $\Emb((H,\hb H),(N,\hb N))$ denotes the space of embeddings of pairs with the $C^\infty$-topology (see \cite[Section 2.3]{joaoTriads}). Let $\K_p^\delta(N)$ denote the same underlying set with the discrete topology.
        \item The assignments $[p]\mapsto \K_p(N)$ and $[p]\mapsto \K_p^\delta(N)$ define semisimplicial spaces where the face map $d_i$ forgets $(t_i,\phi_i).$
        \item Let $\K^\delta(N)$ be the simplicial complex with vertices $\K_0^\delta(N)$, and where a set $\{(t_0,\phi_0),\cdots,(t_p,\phi_p)\}$ is a $p$-simplex if, when written with $t_0<\cdots< t_p$, it satisfies $((t_0,\phi_0),\cdots, (t_p,\phi_p))\in \K_p^\delta(N)$, or equivalently, when the cores of $\phi_i$ are pairwise disjoint.
    \end{enumerate}We will often denote a vertex $(t,\phi)$ simply by $\phi$, as $t$ is determined by $\phi$. Observe that a $p$-simplex of $\K^\delta_\bullet(N)$ is determined by its unordered set of vertices, and hence there is a natural homeomorphism $|\K_\bullet^\delta(N)|\cong |\K^\delta(N)|$ by choosing the evident total ordering on the vertices of $\K^\delta(N)$, where the left $|-|$ stands for the geometric realization of a semisimplicial space and the right for the geometric realization of a simplicial complex.
\end{defn}

\begin{teo}\label{main geometric theorem}
    If $N$ is a compact manifold triad of dimension $2n+1\geq 7$, where $\hvb N$ is non-empty, $\hb N$ is path-connected and $(N,\hb N)$ is $2$-connected, then $|\K_\bullet(N)|$ is $\lfloor \frac{\bar{g}(N)- \usr(\ZZ[\pi_1(N)])-3}{2}\rfloor$-connected.
\end{teo}

The proof of \cref{main geometric theorem} is completely analogous to \cite[Thm. 5.6]{GRWI} with the necessary adaptations to treat the non-simply connected case from \cite[Thm. 4.7]{Friedrich2017}. Roughly speaking, we will proceed as follows:
\begin{enumerate}[label=Step \arabic*,leftmargin=*]
    \item\label{Step 1: geometric} Associate an $(\varepsilon,\Lambda)$-quadratic module pair $\I(N)$ for a certain form parameter $(\varepsilon,\Lambda)$ over $\ZZ[\pi_1(\hb N)]$ together with a map of simplicial complexes
    \[\K^\delta(N)\to \Ka(\I(N)).\]
    \item\label{Step 1.5: geometric} Relate the stable genus of $N$ with the stable Witt index of $\I(N)$ in the form of $\bar{g}(N)\leq \bar{g}(\I(N)).$
    \item\label{Step 2: geometric} Prove that the map above satisfies the conditions of Perlmutter's generalization of Hatcher and Wahl's \textit{coloring lemma} \cite[Lemma 6.3]{Perlmutter2018}, which conveniently distills the crucial arguments of \cite[Lemma 5.5]{GRWI}. Applying this result, we obtain from \cref{main algebraic theorem} that $\K^\delta(N)$ is weakly Cohen--Macaulay of dimension $\lfloor\frac{\bar{g}(N) - \usr(\ZZ[\pi_1(N)])-1}{2} \rfloor$, and in particular, its realization is $\lfloor \frac{\bar{g}(N)- \usr(\ZZ[\pi_1(N)])-3}{2}\rfloor$-connected.
    \item\label{Step 3: geometric} Proceed as in the proof of \cite[Thm. 5.6]{GRWI} to deduce the desired connectivity of $|\K_\bullet(N)|.$
\end{enumerate}

\subsubsection{The quadratic module pair associated to a triad.}\label{quadratic module assoc section} We start by implementing \ref{Step 1: geometric}. Given a manifold triad $N$, recall that we have a collar of $\hb N$ on $N$ given by an inwards pointing vector field, hence there is a map $s:\Fr_k(\hb N)\to \Fr_{k+1}(N)$ over the inclusion $\hb N\hookrightarrow N$ induced by the collar, where $\Fr_k(-)$ denotes the $k$-frame bundle. Given two triads $N$ and $N'$, an \textit{immersion of pairs} $f:(N,\hb N)\looparrowright (N',\hb N')$ is a smooth map $f:N\to N'$ such that $f^{-1}(\hb N')=\hb N$ and $\mathrm{D}f:(TN,T\hb N)\to (TN',T\hb N')$ is a collared bundle map. The following definition is analogous to \cite[Defn. 4.4]{Friedrich2017}.

\begin{defn}\label{the quadratic module of immersed discs}
    Let $2n+1\geq 7$ and $N$ be a compact $(2n+1)$-manifold triad where $\hb N$ is path-connected and $(N,\hb N) $ is $2$-connected, equipped with a \textit{framed basepoint}, i.e. a point $b_{\hb N}\in \Fr_{2n}(\hb N)$, which, in particular, induces an orientation at $*$ which is compatible with $s(b_{\hb N})\in \Fr_{2n+1}(N)$, where $*$ is the image of $b_{\hb N}$ under the projection $\Fr_{2n}(\hb N)\to \hb N$. Let $\pi$ denote $\pi_1(\hb N,*)\cong \pi_1(N,*)$.
    \begin{enumerate}[label=(\arabic*),listparindent=\parindent]
        \item We consider the ring $\ZZ[\pi]$ with involution given by $\bar{g}\coloneqq \omega_1(g)g^{-1}\in \ZZ[\pi]$, where $\omega_1(g):\pi\to \ZZ^\times$ is the first Stiefel--Whitney class of $\hb N$. Let $I_{n+1}^{\mathrm{fr}}(N)$ be the set of regular homotopy classes\footnote{Here, we mean homotopy of maps of pairs through immersions of pairs.} of immersions of pairs $i:(D^{n+1}\times D^n,S^n\times D^n)\looparrowright(N,\hb N)$ equipped with a path in $\Fr_{2n}(\hb N)$ from $\mathrm{D}i(b_{S^n\times D^n})$ to $b_{\hb N}$, where $b_{S^n\times D^n}$ is a framed basepoint fixed once and for all.
        We follow \cite[Defn. 4.4]{Friedrich2017} and define $I_n^{\fr}(\hb N)$ as the set of regular homotopy classes of immersions $i:S^n\times D^n\looparrowright \hb N$ equipped with a path in $\Fr_{2n}(\hb N)$ from $\mathrm{D}i(b_{S^n\times D^n})$ to $b_{\hb N}$. Then restriction provides a map of sets
        \[r:I_{n+1}^\fr(N)\to I_n^\fr(\hb N).\]We write $I_{n+1}(N)$ for the set of regular homotopy classes of immersions $i:(D^{n+1},S^n)\looparrowright (N,\hb N)$ together with a homotopy class of a path in $\hb N$ from the image of the basepoint of $S^n$ and $*$ relative to the endpoints, and similarly $I_n(\hb N)$ for the analogous definition from loc.cit. We define $I_{n+1}^{\tn}(N)$ as the image of the restriction map $\mathrm{fgt}:I_{n+1}^\fr(N)\to I_{n+1}(N)$ and similarly define $I_n^\tn(\hb N)$. We remark that $I_{n+1}^{\tn}(N)$ is exactly the subset of those immersed discs with trivial normal bundle, and similarly for $I_n^{\tn}(\hb N)$.

        Using Smale--Hirsch theory\footnote{See also \cite[Prop. 7.39]{ranicki2002algebraic} for a similar argument.}, one can identify the restriction map  $r:I_{n+1}(N)\to I_n(\hb N)$ with the connecting homomorphism \[\pi_{n+1}(\Fr_{n+1}(N),\Fr_n(\hb N);b_{\hb N})\to \pi_{n}(\Fr_n(\hb N);b_{\hb N})\]of the long exact sequence for the map $\Fr_n(\hb N)\to \Fr_{n+1}(N)$ induced by the collar, where $b_{\hb N}\in \Fr_n(\hb N)$ denotes the image of $b_{\hb N}\in \Fr_{2n}(\hb N)$ under the map $\Fr_{2n}(\hb N)\to \Fr_{n}(\hb N)$ that forgets the last $n$ vectors on a frame. This isomorphism induces $\ZZ[\pi]$-module structures on both sets making the map a morphism of modules, as $\pi\cong \pi_1(\Fr_n(\hb N))$ since $n\geq 3$. Under this isomorphism, the action of $\pi$ corresponds to concatenating the paths ending in $*$ with loops in $\pi.$ The subsets $I^\tn_{n+1}(N)\subseteq I_{n+1}(N)$ and $I^\tn_n(\hb N)\subseteq I_n(\hb N) $ are $\ZZ[\pi]$-submodules, as they are images of $\ZZ[\pi]$-linear maps.
        \item There is a map of $\ZZ[\pi]$-modules
        \[\lambda:I^\tn_n(\hb N)\otimes_{\ZZ[\pi]} I^\tn_n(\hb N)\to \ZZ[\pi]\]constructed in \cite[Defn. 4.4 and Lemma 4.6]{Friedrich2017}. Given two regular homotopy classes of immersed spheres $a,b\in I_n^\tn(\hb N)$, which we may suppose to be represented by spheres intersecting transversely in a finite set of points, we will only use that $\lambda(a,b)$ is a sum over points in $a\cap b.$ In particular, $\lambda(a,b)=0$ if $a$ and $b$ can be represented by disjoint spheres. The converse direction holds as well by applying the Whitney trick, see \cite[Cor. 7.30]{ranicki2002algebraic}.
        \item Similarly, there is a map of sets
        \[\mu: I_n^{\tn}(\hb N)\to \ZZ[\pi]/\Lambda_{\min}\]where $\Lambda_{\min}\coloneqq \{a-(-1)^n\bar{a}:a\in \ZZ[\pi]\}$. Given an element $a\in I_n^\tn(\hb N)$ represented by a self-transverse immersed sphere $i$, then $\mu(a)$ is a sum over all self-intersection points, i.e. all $x\in \hb N$ such that $i^{-1}(x)$ is not a singleton. In particular, $\mu(a)=0$ if $a$ is represented by an embedded sphere. The converse direction holds again by applying the Whitney trick, see \cite[Prop. 11.24]{ranicki2002algebraic}.
    \end{enumerate}
\end{defn}

The following lemma is an analog of \cite[Lemma 4.6]{Friedrich2017} in the context of quadratic module pairs.

\begin{lemma}\label{quadratic module pair for triad}
    Let $N$ be as in \cref{the quadratic module of immersed discs}. The triple $\I(N)\coloneqq (r:I_{n+1}^\tn(N)\to I_n^\tn(\hb N), \lambda, \mu)$ is a $((-1)^n,\Lambda_{\min})$-quadratic module pair, provided $(N,\hb N)$ is $2$-connected and $n\geq 3$.
\end{lemma}
\begin{proof}
    This follows from \cite[Lemma 4.6]{Friedrich2017}\footnote{One comment deserves to be made in regard to the proof of \cite[Lemma 4.6]{Friedrich2017}. Friedrich deduces loc.cit. by using \cite[Thm. 5.2]{wall1970surgery}. The property $(2)$ in \cref{quadratic module pair} of the quadratic refinement follows from \cite[Thm. 5.2.(v)]{wall1970surgery}, which, as pointed out in a footnote, does not hold in general. However, one checks (from the general formula given in the mentioned footnote) that this property holds, when the immersed sphere has trivial normal bundle. In ours and in Friedrich's case, this holds by the definition of $\I(N)$, thus this result can be applied.} after checking that $\lambda$ and $\mu$ restrict to $0$ along the map $I_{n+1}^\tn(N)\to I_n^\tn(\hb N).$ We start with $\mu$. Let $f:(D^{n+1},\partial D^{n+1})\looparrowright (N,\hb N)$ be an immersion with trivial normal bundle. It suffices to show that $f$ is regularly homotopic to an embedding, in which case $f|_{\partial D^{n+1}}$ will also be an embedding and hence has vanishing $\mu.$ We present the argument for $n\geq 4$, following the ideas of \cite[Thm. C.3]{BP}, by using higher-dimensional relative versions of the Whitney trick to remove self-intersections of $f$. It was communicated to us by Alexander Kupers and Manuel Krannich that loc.cit. can be extended to $n=3$, using different methods, and will appear in forthcoming work of these authors. The same modifications to prove our case can also be done. First, by transversality, we can assume that $f$ intersects itself transversely, in which case the space $S_2(f)\coloneqq \{(x,y)\in (D^{n+1})^{\times 2}-\Delta |~f(x)=f(y)\}$ (where $\Delta$ denotes the diagonal) is a $1$-dimensional compact manifold with boundary $S_2(f|_{\partial D^{n+1}}).$ We can produce a regular homotopy of immersions such that $S_2(f)$ does not have any closed components, using that $(D^{n+1},\partial D^{n+1})$ is $0$-connected, $(N,\hb N)$ is $1$-connected, and $n\geq 2$, using the same adaptation of \cite[Lemma C.6]{BP} as in \cite[Prop. 5.1.15]{joaoTriads}. One can perform a similar adaptation to \cite[Lemma C.4]{BP} to remove the remaining components of $S_2(f)$ (which are now all intervals), using $n\geq 4$, $(D^{n+1},\partial D^{n+1})$ is $1$-connected and that $(N,\hb N)$ is $2$-connected. Hence, our original immersion $f$ is regularly homotopic to an embedding, and hence $\mu(f|_{\partial D^{n+1}})=0,$ as desired.

    We now treat the case of $\lambda$. Let $f,g:(D^{n+1},\partial D^{n+1})\looparrowright (N,\hb N)$ be two immersions with trivial normal bundle and denote by $f^\partial$ and $g^{\partial}$ their restrictions to $\partial D^{n+1}.$ It suffices to show that there are regular homotopies of $f$ and $g$ to disjoint immersions, in which case $\lambda([f^\partial],[g^\partial])=0$ as it is given as a sum along the set of points in a transversal intersection of two representatives (which is empty in this case). Following the strategy of the previous case, we can find regular homotopies from $f$ and $g$ to embeddings. Now, we apply \cite[Thm. C.3]{BP} to find an isotopy of embeddings making them disjoint, which is possible as $(D^{n+1},\partial D^{n+1})$ is $1$-connected and $(N,\hb N)$ is $2$-connected. Once again, loc.cit. assumes $n\geq 4$, however the case $n=3$ will appear in forthcoming work of Alexander Kupers and Manuel Krannich. This finishes this proof. 
\end{proof}

\begin{rmk}
    In the proof of the previous lemma and in the forthcoming proof of \cref{main geometric theorem} we rely on an extension of \cite[Thm C.3]{BP} to dimension $7$. These are, however, the only steps in the argument where such extension is used. If one does not assume it, one needs to additionally require $n\geq 4$ in \cref{main main}. 
\end{rmk}

\begin{comment}By \cite[Thm. 1]{Hudson_1972} (best stated for our purposes in \cite[Thm. 5.13]{BP}), $f$ is homotopic (as a map of pairs) to an embedding $g$, since $n\geq 3$, $(D^{n+1},\partial D^{n+1})$ is $1$-connected and $(N,\hb N)$ is $2$-connected. We want to lift such a homotopy to a regular homotopy of immersions fixed on the endpoints. This will be possible if the homotopy fiber of the forgetful map \[\mathrm{Imm}((D^{n+1},\partial D^{n+1}),(N,\hb N))\to \Map((D^{n+1},\partial D^{n+1}),(N,\hb N))\]at $f$ is path-connected. By Smale-Hirsch theory, this fiber identifies with the space of lifts of pairs
    \[(\Hom(TD^{n+1},f^*TN),\Hom(T\partial D^{n+1},f^*T\hb N))\to (D^{n+1},\partial D^{n+1})\]where for two bundles $\xi,\eta$ over a space $X$, we denote by $\Hom(\xi,\eta)\to X$ the fiber bundle of bundle morphisms from $\xi$ to $\eta$, i.e. the fiber at $x\in X$ is the space of linear maps $\xi_x\to \eta_x$. Here, the map $\Hom(T\partial D^{n+1},f^*T\hb N)\to \Hom(TD^{n+1},f^*TN)$ is induced by the collars on $(TD^{n+1},T\partial D^{n+1})$ and $(TN,T\hb N)$. Since $f$ has trivial normal bundle, $n\geq 1$, and the bundle pair $(TD^{n+1}\oplus \smash{\underline{\RR}} ,T\partial D^{n+1}\oplus \smash{\underline{\RR}})$ admits a trivialization, we deduce that $(f^{*}TN,f^*T\hb N)$ is a trivial bundle of pairs. Hence, we conclude that the fiber bundle above is isomorphic to the \end{comment}

We will now proceed by defining the aforementioned map of simplicial complexes
\[\K^\delta(N)\to \Ka(\I(N))\]which amounts to providing a map between the sets of vertices which is compatible with the condition of a subset forming a $p$-simplex. To do so, we consider the following constructions:

\begin{enumerate}[label={}]
    \item \textbf{Hyperbolic elements}. We will start by defining a map of $((-1)^n,\Lambda_{\min})$-quadratic module pairs $\hyp_\ZZ\to \I(H)$ over $\ZZ$, where we fix the framed basepoint $b_{\hb H}$ as in \cite[233]{GRWI}\footnote{Note that in \cite{GRWI}, $H$ denotes the manifold $\hb H$ in the current paper.}. To do so, consider the following orientation-preserving embeddings of pairs $\bar{e}:(S^n\times D^{n+1}_+,S^n\times \partial_0D^{n+1}_+)\hookrightarrow (V_1,\hb V_1)$ and $\bar{f}: (D^{n+1}\times D^{n},S^n\times D^{n})\hookrightarrow (V_1,\hb V_1)$ defined in \cite[Defn. 4.1.4]{joaoTriads}, and let $e$ and $f$ denote their restrictions to the subspaces $S^n\times \{0\}$ and $D^{n+1}\times \{0\}$, respectively. By construction, $e$ and $f$ are embeddings with trivial normal bundle which intersect transversely at exactly one point. We can choose paths from the images of the basepoint under $e$ and $f$ to the basepoint of $H$. (Observe that, since $\hb H$ is simply connected, there is a unique homotopy class of such paths.) Hence, for $[e]\in I_n^\tn(\hb H)$ and $[f]\in I_{n+1}^\tn(H)$, we have $\lambda([e],[e])=0=\lambda(r[f],r[f])$, $\lambda([e],r[f])=1$, and $\mu([e])=0=\mu(r[f]).$ In other words, $[e]$ and $[f]$ determine a map of quadratic module pairs $\hyp_\ZZ\to \I(H).$

    \item \textbf{Naturality}. Given $(N,b_{\hb N})$ and $(N',b_{\hb N'})$ manifold triads with framed basepoints, a \textit{morphism} $(\phi,\sigma):(N,b_{\hb N})\to (N',b_{\hb N'})$ is the data of a codimension $0$ embedding of pairs $\phi:(N,\hb N)\hookrightarrow (N',\hb N')$ together with a path $\sigma$ in $\Fr_{2n}(\hb N')$ from $\mathrm{D}\phi(b_{\hb N})$ to $b_{\hb N'}$\footnote{Observe that the existence of this path implies that $\phi$ is orientation-preserving with respect to the orientations induced by the framed basepoints.}. Then such a morphism induces a morphism $(\phi,\sigma)_*:\I(N)\to \I(N')$ of the underlying pairs of abelian groups satisfying $\lambda_{N'}\circ ((\phi,\sigma)_*,(\phi,\sigma)_*)=\phi_*\circ \lambda_N$, where $\phi_*:\ZZ[\pi_1(\hb N,*_{\hb N})]\to \ZZ[\pi_1(\hb N',*_{\hb N'})]$ is induced by $\phi$ and the path $\sigma,$ and $\mu_{N'}\circ (\phi,\sigma)_*=\phi_*\circ \mu_N$, which is well-defined as $\phi_*$ takes $\Lambda_{\min}(\ZZ[\pi_1(\hb N)])$ to $\Lambda_{\min}(\ZZ[\pi_1(\hb N')])$.

    \item \textbf{Disjointness}. Given two morphisms of triads with framed basepoints \[\smash{(H,b_{H})\overset{(\phi_0,\sigma_0)}{\to} (N,b_{\hb N})\overset{(\phi_1,\sigma_1)}{\leftarrow} (H,b_{H})}\]such that the images of the cores of $\phi_0$ and $\phi_1$ are disjoint, then the submodules $(\phi_0,\sigma_0)_*(\hyp_\ZZ) $ and $(\phi_1,\sigma_1)_*(\hyp_\ZZ)$ of $ \smash{\I(N)}$ (seeing $\hyp_\ZZ$ as a submodule of $\I(H)$ using the map defined above and \cref{morphism from nondegenerate means split injective}) are orthogonal. This follows by linearity as the cores of $\phi_0(H)$ and $\phi_1(H)$ are disjoint.
\end{enumerate}

\begin{convention}\label{convention on germs and framings}
    From now onwards, given a triad equipped with a germ of an embedding of pairs $c:(-\delta,0]\times (\RR^{2n}_+,\partial \RR^{2n}_+)\hookrightarrow (N,\hb N)$ as in \cref{the geometric complexes}, we always fix $b_{\hb N} $ to be induced by $\mathrm{D}c$ and the Euclidean framing at $(0,0)$ in $(-\delta,0]\times \partial\RR^{2n}_+$. 
\end{convention}

We proceed by constructing a map $\phi_*:\I(H)\to \I(N)$ of the underlying pairs of abelian groups for every vertex $\phi\in \K_0^\delta(N).$ Given such $\phi$ and assuming the convention above, there is a path $\sigma$ in $\Fr_{2n}(\hb N)$ from $\mathrm{D}\phi(b_{\hb H})$ to $b_{\hb N}$ (see paragraph before \cite[(5.4)]{GRWI}), which defines a map $(\phi,\sigma)_*:\I(H)\to \I(N)$ satisfying the properties mentioned above. One checks that, together with the map $\hyp_\ZZ\to \I(H)$, this induces a map of $((-1)^n,\Lambda_{\min})$-quadratic module pairs $\phi_*:\hyp_{\ZZ[\pi]}\to \I(N).$ By the above discussion on disjointness, given a $p$-simplex $\{\phi_0,\cdots, \phi_p\}$ of $\K^\delta(N)$, then $\{(\phi_0)_*, \cdots, (\phi_p)_*\}$ is a $p$-simplex in $\Ka(\I(N))$. Hence, the association $\phi\mapsto \phi_*$ defines a map of simplicial complexes
\begin{equation}\label{the map from geometric to algebraic}
    \K^\delta(N)\to \Ka(\I(N))
\end{equation}hence finishing our first step towards the proof of \cref{main geometric theorem}.

\subsubsection{Relating geometric and algebraic stable genera.} We now proceed with \ref{Step 1.5: geometric}. We start with the following observation relating the unstable genus of $N$ with the unstable Witt index of $\I(N).$

\begin{rmk}\label{bound in genus by algebraic}
    Let $N$ be a triad with a germ of an embedding as in \cref{convention on germs and framings}. From the discussion above, we observe that $g(N)\leq g(\I(N))$ by the following argument: given an embedding $\phi:(V_g,\hb V_g)\hookrightarrow (N^\circ, \hb N^\circ)$, we obtain $g$-many orientation-preserving embeddings of triads $(e_i,\sigma_i):(H,\hb H)\hookrightarrow (N,\hb N)$ by attaching thickened paths to the restrictions of $\phi$ to each connected summand $V_1\subseteq V_g$, which can be chosen to be disjoint for $n\geq 2$. Moreover, these can be extended to morphisms of triads with framed basepoints, since the embeddings are orientation-preserving.  Thus, the resulting embeddings $\phi_i$ have pairwise disjoint cores and hence represent $g$-many pairwise orthogonal hyperbolic submodules of $\I(N)$. Hence $g(\I(N))\geq g.$ 
\end{rmk}

Observe that the above remark does not automatically imply that $\bar{g}(N)\leq \bar{g}(\I(N))$, as it does not follow from above that $g(N\natural V_g)\leq g(\I(N)\oplus \hyp^g)$ (only that $g(N\natural V_g)\leq g(\I(N\natural V_g))$). Nonetheless, we will show this by proving the following result. 

\begin{convention}\label{framed basepoint of stabilization}
We will always see $N\natural V_g$ as a triad with the framed basepoint $b_{\hb N}$. 
\end{convention}

\begin{lemma}\label{bound in stable genus by algebraic}
    Let $N$ be as in \cref{quadratic module pair for triad} where $\hvb N$ is non-empty and $g\geq 0$, then there is an isomorphism of quadratic module pairs
    \[\I(N)\oplus \hyp^g\xrightarrow{\cong} \I(N\natural V_g). \]In particular, $\bar{g}(N)\leq \bar{g}(\I(N))$.
\end{lemma}
\begin{proof}
    We start by constructing a map of quadratic module pairs
    \[\psi:\I(N)\oplus \hyp^g\to \I(N\natural V_g),\]for which it suffices to construct maps of quadratic module pairs $\psi_0:\I(N)\to \I(N\natural V_g)$ and $\psi_1:\hyp^g\to \I(N\natural V_g)$ whose images are orthogonal. We define $\psi_0\coloneqq(i,c)_*$ (recall the naturality constructed in the previous subsubsection) where $i:N\hookrightarrow N\natural V_g$ is the inclusion and $c$ is the constant path in $\Fr_{2n}(\hb N\natural \hb V_g)$ at $b_{\hb N}$ (recall \cref{framed basepoint of stabilization}). To define $\psi_1$, we choose a morphism of triads with framed basepoint $(j,\sigma):V_g\hookrightarrow N\natural V_g$ where $j$ is the inclusion map, and precompose $(j,\sigma)_*$ with $\hyp_\ZZ^{g}\to \I(V_g)$ defined as before (replacing $H$ by $V_g$). Then we define $\psi_1$ as the canonical extension of scalars $\hyp^g\to \I(N\natural V_g)$ extending $\hyp_{\ZZ}\to \I(V_g)\to \I(N\natural V_g).$ It is clear from the discussion on disjointness of the previous subsubsection that the images of $\psi_0$ and $\psi_1$ are orthogonal, as $i(N)$ is disjoint from the cores of $j(V_g)$. Hence, we obtain a unique map $\psi:\I(N)\oplus \hyp^g\to \I(N\natural V_g)$ extending $\psi_0$ and $\psi_1.$

    We now proceed by showing that $\psi$ is an isomorphism of pairs of $\ZZ[\pi_1(\hb N)]$-modules. Observe that $\psi$ extends to a map of pairs of $\ZZ[\pi_1(\hb N)]$-modules $\psi':\Ino(N)\oplus \hyp^g\to \Ino(N\natural V_g)$, where $\Ino(N)$ is the pair $(I_{n+1}(N)\to I_n(\hb N))$ defined in \cref{the quadratic module of immersed discs} and similarly for $N\natural V_g$, using the inclusion $\I(N\natural V_g)\to \Ino(N\natural V_g)$ and the map $(i,c)_*:\Ino(N)\to \Ino(N\natural V_g)$ defined analogously to the map above. We will proceed in the following two steps:
    \begin{enumerate}[label=(\textit{\alph*})]
        \item\label{first psi} Prove that $\psi'$ is an isomorphism of pairs of $\ZZ[\pi_1(\hb N)]$-modules.
        \item\label{then surj} Prove that $\psi$ is surjective, i.e. both maps $I_{n+1}^{\tn}(N)\oplus (H')^g\to I_{n+1}^{\tn}(N\natural V_g)$ and $I_{n}^{\tn}(\hb N)\oplus H^g\to I_{n}^{\tn}(\hb N\natural \hb V_g)$ are surjective.
    \end{enumerate}This implies that $\psi$ is an isomorphism.

    To prove \ref{first psi}, we first claim that $\psi$ agrees with the following square
    \begin{equation}\label{translating psi into frames}
        \begin{tikzcd}
        \pi_{n+1}(\Fr_{n+1}(N)\vee V_g,\Fr_{n}(\hb N)\vee \hb V_g)\arrow[r, "\pi_{n+1}(i\vee s)"]\arrow[d, "\delta"] & \pi_{n+1}(\Fr_{n+1}(N\natural V_g),\Fr_n(\hb N\natural \hb V_g)) \arrow[d,"\delta"]\\
        \pi_n(\Fr_n(\hb N)\vee \hb V_g)\arrow[r, "\pi_n(i\vee s|_{\hb V_g})"] & \pi_n(\Fr_n(\hb N\natural \hb V_g))
    \end{tikzcd}
    \end{equation}where $s:(V_g,\hb V_g)\to (\Fr_{n+1}(V_g),\Fr_n(\hb V_g))\to (\Fr_{n+1}(N\natural V_g),\Fr_{n}(\hb N\natural \hb V_g))$ is given by the composition of the choice of an $(n+1)$-framing on $V_g$ that restricts to an $n$-framing on $\hb V_g$ (which exists, because $(V_g,\hb V_g)$ admits a framing, i.e. a framing on $\hb V_g$ and a framing on $V_g$ extending the one-stabilized framing on $\hb V_g$), and the map on frame bundles induced by the inclusion $j:V_g\hookrightarrow N\natural V_g,$
    under the following identifications:
    \begin{enumerate}
        \item The isomorphism \[I_{n+1}(N)\oplus (H')^g\xrightarrow{\cong} \pi_{n+1}(\Fr_{n+1}(N),\Fr_n(\hb N))\oplus (H')^g\xrightarrow{\cong} \pi_{n+1}(\Fr_{n+1}(N)\vee V_g,\Fr_{n}(\hb N)\vee \hb V_g)\]where the first map is the identification in \cref{the quadratic module of immersed discs} using Smale--Hirsch theory, and the second map is given by identifying $(H')^g\cong \pi_{n+1}(V_g,\hb V_g)\otimes \ZZ[\pi_1(\hb N)]$ together with the isomorphism
        \[\pi_{n+1}(B,A)\oplus (\pi_{n+1}(V_g,\hb V_g)\otimes \ZZ[\pi_1(A)])\to \pi_{n+1}(B\vee V_g,A\vee \hb V_g)\]which holds for any $2$-connected pair $(B,A)$, as a consequence of the Blakers--Massey theorem for the square induced by the map of pairs $(B,A)\to (B\vee V_g,A\vee \hb V_g)$ (see e.g. \cite[Thm. 4.2.3]{Munson_Volić_2015}), together with the fact that $(V_g,\hb V_g)$ is an $n$-connected pair and $\hb V_g$ is $(n-1)$-connected. 
        \item The isomorphism \[I_{n}(\hb N)\oplus H^g\xrightarrow{\cong} \pi_{n}(\Fr_n(\hb N))\oplus H^g\xrightarrow{\cong} \pi_{n}(\Fr_{n}(\hb N)\vee \hb V_g)\]is defined analogously. Additionally, we identify the rightmost pair as $\Ino(N\natural V_g)$, again by Smale--Hirsch theory.
    \end{enumerate}The proof of this claim follows by unravelling definitions together with the fact that the identification of $I_{n+1}(N)\cong \pi_{n+1}(\Fr_{n+1}(N),\Fr_n(\hb N))$ (and the $\hb$-versions thereof) is functorial on morphisms of triads with framed basepoints. We leave this check to the reader. Therefore, it suffices to show that $\pi_{n+1}(i\vee s)$ and $\pi_n(i\vee s|_{\hb V_g})$ are isomorphisms. We start with the latter case by considering the following diagram
    \begin{equation}\label{retraction argument}
    \begin{tikzcd}
        \Fr_n(\hb N)\arrow[r]\arrow[d] & \Fr_n(\hb N)\vee \hb V_g \arrow[d]\arrow[r] & \Fr_n(\hb N\natural \hb V_g) \arrow[d]\\
        \hb N \arrow[r] & \hb N\vee \hb V_g \arrow[r, "\simeq" ] & \hb N\natural \hb V_g
    \end{tikzcd}\end{equation}where the vertical maps are the appropriate projections from the frame bundles. Observe that the outer square is homotopy cartesian, as the frame bundle of a codimension $0$ submanifold $X\subseteq X'$ is pulled back from the frame bundle of $X'$. On the other hand, the left square is homotopy cocartesian, since it is the wedge of two homotopy cocartesian squares. Since the map $\Fr_n(\hb N)\to \hb N$ is $n$-connected (since the fiber, i.e. the Stiefel manifold $V_n(\RR^{2n})$ is $(n-1)$-connected) and $\Fr_n(\hb N)\to \Fr_n(\hb N)\vee \hb V_g$ is $(n-1)$-connected, as $\hb V_g$ is $(n-1)$-connected, we obtain that the left square is homotopy $(2n-2)$-cartesian by the Blakers--Massey theorem (see e.g. \cite[Thm. 4.2.1]{Munson_Volić_2015}). From this fact, we obtain that the map on vertical fibers of the rightmost square is $(2n-2)$-connected, which implies that on the $n$-th homotopy group, the rightmost top horizontal map is surjective, provided $2n-2\geq n$ (which holds as $n\geq 2$). However, this map is also injective, since the composite with the map on $\pi_n$ of the vertical fibers of the right square is an isomorphism. Thus, this map is an isomorphism, and hence $\smash{\pi_n(i\vee s|_{\hb V_g})}$ is an isomorphism. Observe that the same argument holds by replacing $\Fr_n(-)$ by $\Fr_{n+1}(-)$, $\hb N$ by $N$ and $\hb V_g$ with $V_g$, now using that $2n-2\geq n+1$ since $n\geq 3$. By the five-lemma, this implies that $\pi_{n+1}(i\vee s)$ is an isomorphism, hence proving \ref{first psi}.

We move now to proving \ref{then surj}. Start by observing that, as $(V_g,\hb V_g)$ is framed, the section $s:(V_g,\hb V_g)\to (\Fr_{n+1}(V_g),\Fr_n(\hb V_g))$ used above can be chosen to extend to a section $s':(V_g,\hb V_g)\to (\Fr_{2n+1}(V_g),\Fr_{2n}(\hb V_g))$. Thus, we have a commutative square
\[\begin{tikzcd}
        \pi_{n+1}(\Fr_{2n+1}(N)\vee V_g,\Fr_{2n}(\hb N)\vee \hb V_g)\arrow[r, "\pi_{n+1}(i\vee s')"]\arrow[d, "\delta"] & \pi_{n+1}(\Fr_{2n+1}(N\natural V_g),\Fr_{2n}(\hb N\natural \hb V_g)) \arrow[d,"\delta"]\\
        \pi_n(\Fr_{2n}(\hb N)\vee \hb V_g)\arrow[r, "\pi_n(i\vee s'|_{\hb V_g})"] & \pi_n(\Fr_{2n}(\hb N\natural \hb V_g))
    \end{tikzcd}\]which maps to the previous analogous square. By considering the analogous diagram to \eqref{retraction argument}, one shows that the horizontal maps are surjective.\footnote{Observe that one does not obtain that the maps are isomorphisms, since the left vertical maps of the analogous diagram to \eqref{retraction argument} are only $0$-connected.} However, this diagram agrees with a map of pairs of $\ZZ[\pi_1(\Fr_{2n}(\hb N))]$-modules \[\tilde{\psi}:\Ino^{\fr}(N)\oplus \hyp_{\ZZ[\pi_1(\Fr_{2n}(\hb N)]}^g\to \Ino^{\fr}(N\natural V_g)\]where $\Ino^{\fr}(N)$ is the pair of modules $I_{n+1}^{\fr}(N)\to I_n^{\fr}(\hb N)$. Since this map is surjective and the map of pairs of abelian groups $\Ino^{\fr}(N\natural V_g)\to \I(N\natural V_g)$ also is (by definition), it follows that $\psi$ is surjective. This finishes the proof of \ref{then surj}, and thus finishes this proof.
\end{proof}

\subsubsection{Link lifting property.} We proceed with \ref{Step 2: geometric}. More precisely, we prove the following analog to \cite[Lemma 5.5]{GRWI} and \cite[Thm. 4.7]{Friedrich2017}.

\begin{lemma}\label{the main discrete geometric}
    Let $N$ be a compact manifold triad of dimension $2n+1\geq 7$, where $\hvb N$ is non-empty, $\hb N$ is path-connected and $(N,\hb N)$ is $2$-connected. Then $\K^\delta(N)$ is weakly Cohen--Macaulay of dimension $\lfloor\frac{\bar{g}(N) - \usr(\ZZ[\pi_1(N)])-1}{2} \rfloor$. 
\end{lemma} 

The proof of this statement requires knowledge about the links of vertices in $\K^\delta(N)$ and $\Ka(\I(N))$, so we make the following remark.

\begin{rmk}\label{what is the link of K}
    Given a $p$-simplex $\phi=\{\phi_0,\cdots,\phi_p\}$ of $\K^\delta(N)$, its link $\lk(\phi)$ is the subsimplicial complex spanned by all vertices $\psi$ whose core is disjoint from the cores of $\phi_i$ for $i=0,\cdots,p$. Similarly, given a $p$-simplex $(\hyp^{p+1}\to \I(N))\in \Ka(\I(N))$, its link is the subsimplicial complex spanned by all vertices $j$ which are orthogonal to $i$, which corresponds to the complex of all maps $j:\hyp\to \I(N)$ whose values $j|_{e},j|_{f}\in I_n(\hb N)$ are represented by immersions that are both disjoint from $i|_{e_i}$ and $i|_{f_i}$ for $i=1,\cdots,p+1$, where $\{e,f\}\subset H$ is the standard basis and $\{e_i,f_i\}_{i=1,\cdots,p+1}$ the standard basis of $H^{p+1}$.
\end{rmk}

\begin{proof}[Proof of \cref{the main discrete geometric}.]
    We shall use \cite[Lemma 6.3]{Perlmutter2018} applied to the map $\K^\delta(N)\to \Ka(\I(N))$ of simplicial complexes. For that, we introduce the \textit{symmetric relation} $\mathcal{R}$ on the set $\K_0^\delta(N)$ in the sense of \cite[Section 6.2]{Perlmutter2018} where $(\phi_0,\phi_1)\in \mathcal{R}$ if the cores of $\phi_0$ and $\phi_1$ intersect transversely\footnote{Here, we mean that the cores intersect at most in $S^n\vee D^{n+1}\backslash \{x\}\subset C$, where $x$ denotes the wedge point (see definition before \cref{the geometric complexes}), and these intersections are transverse.} in $N$. This relation is \textit{edge-compatible} in the sense of loc.cit. as disjointness implies transverse intersection. We check now condition $(i)$ of Lemma 6.3 of loc.cit., which amounts to checking that our map satisfies Definition $6.2$ of loc.cit. In our case, loc.cit. unwraps to the following condition using \cref{what is the link of K}:

    \begin{condition}\label{condition ii}
        Let $y:\hyp\to \I(N) $ and $\{\phi_1,\cdots,\phi_k\}\subset \K^\delta_0(N)$ be embeddings whose cores are pairwise transverse and satisfying $\lambda(\im((\phi_i)_*),y)=0$ for all $i=1,\cdots,k.$ Given another set $\{\psi_1,\cdots,\psi_l\}\subset \K^\delta_0(N)$, there exists a vertex $\Phi\in \K^\delta(N)$ with $\Phi_*=y$ whose core is disjoint from the cores of $\phi_i$ for every $i=1,\cdots, k$ and transverse to the cores of $\psi_j$ for $j=1,\cdots,l.$
    \end{condition}

    To prove this condition, we start by realizing the map $y$ as an immersion of $(H,\hb H)$ into $(N,\hb N)$ by the following argument: recall the standard basis $e,f\in\hyp$ defined after \cref{quadratic module pair for triad}. Let $a\in I^{\tn}_n(\hb N)$ denote the image of $e$ under $y$ and $b\in I^{\tn}_{n+1}(N)$ the image of $f$ under $y$. By the same argument as in \cref{quadratic module pair for triad}, we can represent $b$ by an embedding $F:(D^{n+1}\times D^n,\partial D^{n+1}\times D^n)\hookrightarrow (N,\hb N)$, since $n\geq 3$, $(D^{n+1},\partial D^{n+1})$ is $1$-connected, and $(N,\hb N)$ is $2$-connected. Moreover, we can assume that $F$ is disjoint from $\phi_i$ for all $i$, since by applying \cite[Thm. C.3]{BP} (together with the aforementioned improvement to $n=3$ of Krannich and Kupers, as in \cref{quadratic module pair for triad}) for the $(n+1)$-dimensional cores and the Whitney trick (using $\lambda(\im((\phi_i)_*),y)=0$) for the $n$-dimensional cores in the boundary, we can make $F$ disjoint from the cores of $\phi_i$. 
    
    Now, since $\mu(a)=0$, we can represent $a$ by an embedding $E:S^n\times D^n\hookrightarrow \hb N$ by \cite[Prop. 11.24]{ranicki2002algebraic}, and since $\lambda(a,[F|_{\partial D^{n+1}}])=1$ and $\lambda(a,\im((\phi_i)_*))=0$, we may assume that $E$ intersects $F|_{\partial D^{n+1}}$ at exactly one point and is disjoint from $\phi_i$ for all $i$, by \cite[Cor. 7.30]{ranicki2002algebraic}.  Hence, we obtain an embedding $h:(V_1,\hb V_1)\hookrightarrow (N,\hb N)$ to which we can attach a thickened path (whose endpoint, homotopy class and orientation are determined by $y$) to produce an embedding of $(H,\hb H)$ satisfying the assumptions for a vertex in $\K^\delta(N)$, whose image in $\Ka(\I(N))$ is $y$ which is disjoint from the cores of $\phi_i$. By transversality, we can perturb this embedding to one which is transverse to any set $\{\psi_1,\cdots,\psi_l\}\subset \K^\delta_0(N)$. Hence, we finish the check of \cref{condition ii} and hence of condition $(i)$ of \cite[Lemma 6.3]{Perlmutter2018}.  

    We proceed by checking condition $(iii)$ of \cite[Lemma 6.3]{Perlmutter2018}. Once again, instead of recalling this condition, we unwrap it in our specific case using \cref{what is the link of K}:

    \begin{condition}
        Given a $p$-simplex $\{\phi_0,\cdots, \phi_p\}$ of $\K^\delta(N)$ and a vertex $\phi$ whose core is disjoint from the cores of $\phi_i$ for all $i=0,\cdots, p,$ then $\phi_*$ is orthogonal to $(\phi_i)_*$ for all $i=0,\cdots, p.$ 
    \end{condition}Now, this condition follows directly from the definition of $\lambda_{\I(N)}$ in terms of the transverse intersection of immersions, as in \cref{quadratic module pair for triad}. 
    
    To conclude the proof, we now apply \cite[Lemma 6.3]{Perlmutter2018} to the map $\K^\delta(N)\to \Ka(\I(N))$ and $n=\lfloor\frac{\bar{g}(N) - \usr(\ZZ[\pi_1(N)])-1}{2} \rfloor$, since $\Ka(\I(N))$ satisfies condition $(ii)$ by the following argument. Since $\bar{g}(N)\leq \bar{g}(\I(N))$ by \cref{bound in stable genus by algebraic}, it suffices to show that $\Ka(\I(N))$ is weakly Cohen--Macaulay of dimension $\smash{\geq \lfloor\frac{\bar{g}(\I(N)) - \usr(\ZZ[\pi_1(N)])-1}{2} \rfloor}$. If $\bar{g}(\I(N))\geq \usr((\ZZ[\pi_1(N)])$, then this follows by combining \cref{main algebraic theorem} with \cref{stablewittequalwitt}. If $\bar{g}(\I(N))< \usr((\ZZ[\pi_1(N)]))$, the claim is void. This finishes the proof.
\end{proof}

\subsubsection{Proof of \cref{main geometric theorem}.} We finish the proof of \cref{main geometric theorem} by implementing \ref{Step 3: geometric}. This follows analogously to the proof of \cite[Thm. 5.6]{GRWI} using \cref{the main discrete geometric} (see also \cite[Proof of Cor. 3.8]{Perlmutter2018}). We give the following rough guide to this step in loc.cit. Denote by $\iota:\K_\bullet^\delta(N)\to \K_\bullet(N)$ the canonical map $\K_p^\delta(N)\to \K_p(N)$ induced by the identity map on underlying sets. Define the bisemisimplicial space $D_{\bullet,\bullet}$ whose underlying set of $(p,q)$-simplices $D_{p,q}$ is $\K_{p+q+1}(N)$ and is topologized as a subspace of $\K_p(N)\times \smash{\K^\delta_q(N)}.$ This bisemisimplicial space has two augmentations $\varepsilon:D_{p,q}\to \K_p(N)$ and $\delta:D_{p,q}\to \K_q^\delta(N)$ given by the apparent projections. The proof of \cref{main geometric theorem} follows directly from the following claims:
\begin{enumerate}
    \item As maps from $|D_{\bullet,\bullet}|$ to $|\K_\bullet(N)|$, $|\iota|\circ |\delta|$ is homotopic to $|\varepsilon|:$ this follows verbatim as in \cite[Lemma 5.8]{GRWI}. Thus from \cref{the main discrete geometric}, to show that $|\K_\bullet(N)|$ is $C\coloneqq \lfloor \frac{\bar{g}(N)- \usr(\ZZ[\pi_1(N)])-3}{2}\rfloor$-connected, it suffices to show that $|\varepsilon|$ is $C$-connected.
    \item By \cite[Prop. 2.7]{GRWI}, it suffices to show that $|\varepsilon_p|:|D_{p,\bullet}|\to \K_p(N)$ is $(C-p)$-connected for every $p\geq 0.$ Observe that $D_{p,\bullet}\subset \K_p(N)\times \K^\delta_\bullet(N)$ is degreewise an open subset and $\K_p(N)$ is Hausdorff\footnote{Since subspaces of Hausdorff spaces are Hausdorff and inverse limits of Hausdorff spaces are Hausdorff, this follows from the fact that the space of $r$-differentiable functions from $H$ to $N$ is Hausdorff for any $r$, which follows from the fact that it is metrizable, by \cite[Thm. 4.4.(a) of Chapter 2]{Hirsch1976}.}, so by loc.cit. Cor. $2.9$, it suffices to show that $|\varepsilon_p^{-1}(\phi)_\bullet|$ is $(C-p-1)$-connected for every $(t,\phi)\in \K_p(N).$
    \item Unwrapping definitions yields that $\varepsilon^{-1}_p(\phi)_q$ agrees with the set of tuples $((t_i,\psi_i))\in \K^\delta_q(N)$ where the core of $\psi_i$ is disjoint from the cores of $\phi$ and $t_0>t.$ This is a subset of the set of $q$-simplices of the link of $\phi$ in $\K^\delta(N)$, and hence we have a map $\varepsilon^{-1}_p(\phi)_\bullet\to \lk_{\Ka(\I(N))}(\phi_*)$. One can show that this map of simplicial complexes satisfies conditions $(i)-(iii)$ of \cite[Lemma 6.3]{Perlmutter2018} for $n=C-p$ (by applying \cite[Lemma 2.1]{GRWI} to bound the weakly Cohen--Macaulay dimension of $\lk_{\Ka(\I(N))}(\phi_*)$ using \cref{main algebraic theorem}) in the same way as \ref{Step 2: geometric}. Thus, we obtain that $|\varepsilon_p^{-1}(\phi)_\bullet|$ is $(C-p-1)$-connected.
\end{enumerate}

\begin{comment}We claim that the induced map $|\varepsilon^{-1}_p(\phi)_\bullet|\to |\lk(\phi)|$ is a homotopy equivalence, by considering an isotopy of embeddings $\lambda_t:\RR\to \RR$ such that $\lambda_0=\id$ and $\lambda_1(\RR)\subseteq (t,+\infty)$, which, once extended to an ambient isotopy of $N$ which restricts to that along the germ of the embedding, moves all embeddings to ones where $t'>t$. By the first claim of \cref{the main discrete geometric}, we obtain that $|\lk(\phi)|$ is $(\lfloor\frac{\bar{g}(N) - \usr(\ZZ[\pi_1(N)])-1}{2} \rfloor-p-2)$-connected. Thus, we obtain the desired claim. \end{comment}

As in \cite[Section 5]{GRWI}, we shall use a slight strengthening of the semisimplicial space $\K_\bullet(N)$ in the remainder of our work.

\begin{defn}\label{the actual complex to use}
    Let $\overline{\K}_\bullet(N)\subset \K_\bullet(N)$ denote the sub-semisimplicial space whose $p$-simplices are those tuples of pairwise disjoint embeddings (and not just their cores as in $\K_\bullet(N)$).
\end{defn}

The following corollary follows completely analogously to \cite[Cor. 5.10]{GRWI}.

\begin{cor}\label{the actual connectivity we use}
    Under the assumptions of \cref{main geometric theorem}, the space $|\overline{\K}_\bullet(N)|$ is $\lfloor\frac{\bar{g}(N) - \usr(\ZZ[\pi_1(N)])-3}{2} \rfloor$-connected.
\end{cor}

\subsection{Homological stability for diffeomorphism groups of manifold triads.}

We start by presenting a convenient model for moduli spaces of manifold triads.

\begin{defn}[Moduli spaces of triads]
    Given $N$ a compact $(2n+1)$-manifold triad together with an embedding $\iota:\vb N\hookrightarrow \RR^\infty_+$, the \textit{moduli space of manifold triads of type $N$} is defined as the quotient
    \[\Mpartial(N)\coloneqq \Emb_{\vb} (N,(-\infty,0]\times \RR^\infty_+)/\Diff_{\vb}(N) \]where $\Emb_{\vb} (N,(-\infty,0]\times \RR^\infty_+)$ denotes the colimit over $\varepsilon>0$ of the space of embeddings of pairs $(N,\hb N)\hookrightarrow (-\infty,0]\times (\RR^\infty_+,\partial \RR^\infty_+)$ extending $(-\varepsilon,0]\times \iota:(-\varepsilon,0]\times\vb N\hookrightarrow (-\varepsilon,0]\times \RR^{\infty}_+$ on a fixed collar of $\vb N$ in $N$ (recall \cite[Section 2.3]{joaoTriads} for the definition of the topology), $\Diff_{\vb}(N)$ denotes the topological group of diffeomorphisms of $N$ which fix $\vb N$ pointwise, and $\Diff_{\vb}(N)$ acts on the space of embeddings by precomposition. (Here, we recall from loc.cit. that we restrict to those diffeomorphisms of a triad $N$ whose differential is a collared bundle map, for the collar on $(TN,T\hb N)$ from \cref{collar convention}.)
\end{defn}

\begin{rmk}\label{description of points of moduli}
    Analogously to \cite[Defn. 6.1]{GRWI}, as a set $\Mpartial(N)$ is the set of submanifold triads $(W,\hb W)\subset (-\infty,0]\times (\RR^\infty_+,\partial\RR^\infty_+)$ such that:
    \begin{enumerate}[label=(\roman*)]
        \item $(W,\hb W)\cap \{0\}\times (\RR^\infty_+,\partial\RR^\infty_+)=\{0\}\times (\vb N,\hvb N)$\footnote{Here, we drop $\iota$ from the notation and just view $\vb N$ as a submanifold of $\RR^\infty_+$.} and $(W,\hb W)$ contains $(-\varepsilon,0]\times (\vb N,\hvb N)$ for some $\varepsilon>0,$
        \item the vertical boundary $(\vb W,\hvb W)$ is precisely $\{0\}\times (\vb N,\hvb N)$,
        \item $(W,\hb W)$ is diffeomorphic to $(N,\hb N)$ relative to $(\vb N,\hvb N).$
    \end{enumerate}
\end{rmk}

\begin{rmk}\label{this models moduli space}
    Observe that $\Mpartial(N)$ is a model for the classifying space $\BDiff_{\vb}(N)$ using the following argument. The quotient map $\Emb_{\vb}(N,(-\infty,0]\times \RR^{\infty}_+)\to \Mpartial(N)$ is a locally trivial fiber bundle by \cite[Lemma A.1]{nathanSing} and the source is weakly contractible by \cite[Thm. 3.3]{nathanSing} (see also \cite[Thm. 2.11]{genauer}).
\end{rmk}

We now introduce \textit{stabilization maps}. Given a compact $2n$-manifold $P\subset \RR^\infty_+$ with non-empty boundary $\partial P\subset \partial \RR^\infty_+$, define $H_P$ as the manifold triad obtained by taking a boundary connected sum of $[0,1]\times P$ with $V_1$, where the sum is performed away from $ \{0,1\}\times P$\footnote{This was denoted by $(\prescript{}{P}{H})$ in \cite{joaoTriads}.}. Fix once and for all an embedding of pairs $(H_P,\hb H_P)\hookrightarrow [0,1]\times (\RR^\infty_+,\partial \RR^\infty_+)$ which restricts to the inclusions $\{0,1\}\times P \subset \{0,1\}\times \RR^\infty_+$. Thus if $\hvb N\neq \emptyset$, gluing a copy of $H_{\vb N}$ to an embedding $e\in \Emb_{\vb} (N,(-\infty,0]\times \RR^\infty_+)$ produces an embedding $e\cup H_{\vb N}\in \Emb_{\vb} (N\cup_{\vb} H_{\vb N},(-\infty,0]\times \RR^\infty_+)$\footnote{Here, we are implicitly fixing a diffeomorphism $(-\infty,0]\cong (-\infty,1]$, e.g. $x\mapsto x+1$}. This map induces a map of moduli spaces
\[s: \Mpartial(N)\to \Mpartial(N\cup H_{\vb N}).\]We present a slight extension to this map, which features in the main result of this section.

\begin{defn}
    Let $N$ be a compact $(2n+1)$-manifold triad together with an embedding $\iota:\vb N\hookrightarrow \RR^\infty_+$, such that $\hvb N$ is non-empty. The \textit{moduli space of manifold triads of stable type $N$} is the disjoint union
    \[\Mst(N)\coloneqq \coprod_{[T]}\Mpartial(T)\]where $[T]$ runs over the set of diffeomorphism classes of manifold triads $T$ with $\vb T=\vb N$ that are \textit{stably diffeomorphic} to $N$ relative to $\vb N$ in the sense of \cite[p.5 (a)]{joaoTriads}, i.e. there exists $g\geq 0$ such that $T\natural V_g\cong N\natural V_g$ relative to $\vb N$. For $g\geq 0$, denote by $\Mst(N)_g\subset \Mst(N)$ the union of path components of those $T$ such that $\bar{g}(T)=g$, see \cref{triads section}.  
\end{defn}

Observe that the map $s$ defined above extends to a map
\[s: \Mst(N)_g\to \Mst(N)_{g+1},\]as $T\cup H_{\vb N}\cong T\natural V_1$ is stably diffeomorphic to $T$, and $\bar{g}(T\cup H_{\vb N})=\bar{g}(T)+1$, as the function $k\mapsto g(T\natural V_k)-k$ is non-decreasing. We now state our main result of this section.

\begin{teo}\label{main no tang}
    If $2n+1\geq 7$, $N$ is connected, $\hvb N$ is non-empty, and $(N,\hb N)$ is $2$-connected, then the map 
    \[s_*:\H_k(\Mst(N)_g)\longrightarrow \H_k(\Mst(N)_{g+1})\]is an isomorphism for $2k\leq g-\usr(\ZZ[\pi_1(N)])-2$ and a surjection for $2k\leq g-\usr(\ZZ[\pi_1(N)]).$
\end{teo}

Inspired by \cite[Cor. 6.4]{GRWI} and \cite[Cor. 4.3]{Friedrich2017}, we observe that the result above has the following consequence on $\H_0,$ whose proof follows completely analogously to loc.cit. by replacing the appropriate terms.

\begin{cor}\label{cancellation result}
    Let $2n+1\geq 7$ and $P$ be a $2n$-manifold with non-empty boundary, and $N$ and $N'$ be two compact connected $(2n+1)$-manifold triads with $\vb N\cong P\cong \vb N'$, such that $N\natural V_g\cong N'\natural V_g$ relative to $P$ for some $g\geq 0$. If $(N,\hb N)$ is $2$-connected and $\bar{g}(N)\geq \usr(\ZZ[\pi_1(N)])+2$, then $N\cong N'$ relative to $P$. 
\end{cor}

\begin{rmk}
    In \cite[Cor. C]{joaoTriads}, the first author gave necessary and sufficient conditions for two triads being stably diffeomorphic, which, when combined with \cref{cancellation result}, gives necessary and sufficient conditions for two triads being \textit{diffeomorphic}, provided that the inclusions of $\hb$ are $2$-connected and their stable genera are high enough.
\end{rmk}

\begin{proof}[Proof of \cref{main main}]
    This result follows directly from \cref{main no tang} by restricting the map $s$ to the component of manifolds diffeomorphic to $N\natural V_g$, which identifies with the map in the introduction.  
\end{proof}

\subsubsection{Proof of \cref{main no tang}.} In this subsubsection, we adapt the strategy of the proof of the analogous \cite[Thm. 6.3]{GRWI} to our case. We focus solely on the points where additional care is required in our context, and leave the full details to the reader. We start by recalling the following notions from \cite[Defn. 6.6]{GRWI}.

\begin{convention}
    A \textit{graded space} is a pair $(X,h_X)$ of a space $X$ and a map $h_X:X\to \NN$, where $\NN$ denotes the set of natural numbers with the discrete topology. For $k\in \NN$, a \textit{degree $k$ map} $f:(X,h_X)\to (Y,h_Y)$ between graded spaces is a map $f:X\to Y$ such that $h_Y\circ f=h_X+k$. When $k=0$, we simply call $f$ a map of graded spaces. 
\end{convention}

\begin{exam}
    The stable genus defines a map $\bar{g}(-):\Mst(N)\to \NN$ (recall that $\bar{g}(N)$ is always finite by \cref{genus is finite}) and, with this grading, the map $s$ defined above is of degree $1$.
\end{exam}

Let us define the main object that is used to connect \cref{main geometric theorem} with \cref{main no tang}, which is the analog of \cite[Defn. 6.7]{GRWI}. To do so, we fix the germ of an embedding $c_W:(-\delta,0]\times (\RR^{2n}_+,\partial \RR^{2n}_+)\hookrightarrow (W,\hb W)$ for every $W\in \Mst(N)$ in the following way.

\begin{convention}\label{germs on moduli}
    Fix a coordinate patch $\partial c:(\RR^{2n}_+,\partial \RR^{2n}_+)\hookrightarrow (\vb N,\hvb N)$ (which is possible since $\hvb N$ is non-empty, by assumption). We may suppose that $H_{\vb N}$ is formed by taking an ambient boundary connected sum of $[0,1] \times \vb N$ with a disjoint copy of $V_1$ along $([0,1]\times \partial c)(B_{1/4}(1/2,0,\cdots,0)). $ Then given $W\in \Mst(N)$, we define the composite \[c_W:(-\varepsilon,0]\times (\RR^{2n}_+,\partial \RR^{2n}_+)\overset{(-\varepsilon,0]\times \partial c}{\hookrightarrow} (-\varepsilon,0]\times(\vb N,\hvb N)\hookrightarrow (W,\hb W)\] for some $\varepsilon$ to be the germ of $W$, where the second map is given by inclusion, recall \cref{description of points of moduli}. From now on, $\overline{\K}_\bullet(W)$ will always be with respect to the germ $c_W$.
\end{convention}

\begin{rmk}\label{the prefered simplex of K(H)}
    The choice of the germ $c_W$ above satisfies the following desirable property. There is a preferred $0$-simplex $(0,\phi)\in \K_0(W\cup H_{\vb N})$ given by the preferred embedding of $H$ into $H_{\vb N}.$
\end{rmk}

\begin{defn}[Resolution of $\Mst(N)$]\label{resolution of moduli}
    We define the semisimplicial space $\X_\bullet(N)$ whose space of $p$-simplices is 
    \[\X_p(N)\coloneqq \coprod_{[T]} \Emb_{\vb} (T,(-\infty,0]\times \RR^\infty_+)\underset{\Diff_{\vb}(T)}{\times} \overline{\K}_p(T)\]where $[T]$ runs over the set of diffeomorphism classes of manifold triads with $\vb T=\vb N$ that are stably diffeomorphic to $N$ relative to $\vb N$, and where the balanced product is taken with respect to the precomposition action on the left hand term and postcomposition action of the right. The face maps of $\X_\bullet(N)$ are induced by the ones of $\overline{\K}_\bullet(T)$, so that $\X_\bullet(N)$ has the structure of an augmented semisimplicial graded space over the graded space $\Mst(N),$ where the grading is given by precomposing the grading of $\Mst(N)$ with the augmentation. 
\end{defn}

Recall from \cite[Defn. 6.6]{GRWI} that, given a function $c:\NN\to \NN$, we say that a map of degree $k$ $f:(X,h_X)\to (Y,h_Y)$ is \textit{$c$-connected} if for every $g\in \NN$, the induced map $f_g:h_X^{-1}(g)\to h_Y^{-1}(g+k)$ is $c(g)$-connected. The following result is analogous to \cite[Prop. 6.8]{GRWI}.

\begin{prop}\label{main hinge}
\leavevmode
    \begin{enumerate}[label=(\roman*)]
        \item If $N$ satisfies the assumptions of \cref{main no tang}, the map $|\X_\bullet(N)|\to \Mst(N)$ of graded spaces is $\lfloor\frac{g - \usr(\ZZ[\pi_1(N)])-1}{2} \rfloor$-connected.
        \item For each $p\geq 0$, there is a commutative diagram 
        \[\begin{tikzcd}
            \Mst(N)\arrow[d, "s"] \arrow[r,"g_p"] & \X_p(N) \arrow[d,"d_p"]\\
            \Mst(N)\arrow[r,"g_{p-1}"] & \X_{p-1}(N)
        \end{tikzcd}\]where $g_p$ (resp. $g_{p-1}$) is a weak homotopy equivalence of degree $p+1$ (resp. $p$).
        \item The face maps $d_0,\cdots, d_p:\X_p(N)\to \X_{p-1}(N)$ are all weakly homotopic.
    \end{enumerate}
\end{prop}
\begin{proof}
    As mentioned above, we only sketch this proof focusing on the necessary inputs to implement the strategy of \cite[Prop. 6.8]{GRWI}. The claim $(i)$ follows analogously from the fact that $\Emb_{\vb} (N,(-\infty,0]\times \RR^\infty_+)\to \Mpartial(N)$ is a locally trivial fiber bundle (see e.g. \cite[Lemma A.1]{nathanSing}) and the connectivity of $\overline{\K}_\bullet(W)$ for all $W\in \Mst(N)$ established in \cref{the actual connectivity we use} (observe that for any $W\in \Mst(N)$, as $n\geq 3$, $(N,\hb N)$ is $2$-connected if and only if $(W,\hb W)$ is). The claim $(ii)$ follows completely analogously, by defining an analog of \cite[Defn. 6.10]{GRWI} and the map $h$ in loc.cit., establishing the analog of Lemma $6.11$ of loc.cit. (see also \cite[Prop. 5.1.26]{joaoTriads} for a similar argument) and also of Lemma $6.12$ (using that $V_1$ admits an orientation reversing diffeomorphism). Finally claim $(iii)$ follows completely analogously to \cite[Prop. 6.8]{GRWI}, once we establish an analog of Lemma 6.13 of loc.cit. (and the analogs of Lemmas 6.14-15 following completely analogous proofs), which we record in a separate lemma below for future reference.   
\end{proof}

\begin{lemma}\label{the twist without tangential}
    If $i_0,i_1:(V_1,\hb V_1)\hookrightarrow (V_2,\hb V_2)$ are disjoint orientation preserving embeddings of pairs into the interior of $V_2$, then there is a diffeomorphism $\sigma\in \Diff_{\vb}(V_2) $ that satisfies $\sigma\circ i_j=i_{1-j}$ for $j=0,1.$ 
\end{lemma}
\begin{proof}
    One observes that the construction of $\sigma\in \Diff_\partial(\hb V_2)$ that we obtain by restricting this problem to the horizontal boundary and using \cite[Lemma 6.13]{GRWI} clearly extends to the interior of $V_2$ and satisfies the desired property. We leave the check to the reader.
\end{proof}

\begin{proof}[Proof of \cref{main no tang}.]
    This follows completely formally from \cref{main hinge} by the same standard spectral sequence argument as presented in \cite[Proof of Thm. 6.3]{GRWI}.
\end{proof}

\subsection{Tangential structures.} 
As mentioned in the introduction, we proceed by proving a generalization of \cref{main no tang} to a stability statement about moduli spaces of tangential structures on a manifold triad (e.g. orientations, spin structures, or framings). This line of generalization (already present in \cite{GRWI,perlspheres,Friedrich2017,Perlmutter2018}) has proven to be useful for calculations in the stable range. See e.g. \cite{torellialgebraicpart} and its application in \cite{evendisc} to an extensive computation of the rational homotopy groups of $\Diff_\partial(D^{2n})$. 

We start by recalling some notions from \cite{joaoTriads}. Let $d\geq 0$ be an integer. A \textit{tangential structure} is a map of pairs $\Theta=(\theta,\theta^\partial):(B,B^\partial)\to (\BO(d),\BO(d-1)).$ Observe that the pullback vector bundle pair $\Theta^*\gamma_d=(\theta^*\gamma_d,(\theta^\partial)^*\gamma_{d-1})$, where $\gamma_d$ denotes the universal $d$-dimensional vector bundle over $\BO(d)$, over $(B,B^\partial)$ admits a preferred collar by pulling back the canonical collar $\gamma_{d-1}\oplus \smash{\underline{\RR}}\to \gamma_d$ (see loc.cit. Section 2.2). Given a compact $d$-manifold triad $N$, a \textit{$\Theta$-structure} on $N$ is a collared bundle map $\ell:(TN,T\hb N)\to (\theta^*\gamma_d,(\theta^\partial)^*\gamma_{d-1}).$ We denote by $\Bunc(N,\Theta)$ the space of $\Theta$-structures on $N$ (following loc.cit. Defn. 2.2.2) and given a collared bundle map $\ell_{\vb}:(T\vb N\oplus \smash{\underline{\RR}},T\hvb N\oplus \smash{\underline{\RR}})\to (\theta^*\gamma_d,(\theta^\partial)^*\gamma_{d-1})$, we denote by $\Buncp(N,\Theta)\subset \Bunc(N,\Theta)$ the subspace of those $\Theta$-structures on $N$ which extend $\ell_{\vb}$, once restricted along a fixed collar $\vb N\times [0,\epsilon)\hookrightarrow N$ (which we leave implicit). The diffeomorphism group $\Diff_{\vb}(N)$ acts on $\Buncp(N,\Theta)$ by precomposition, and we define the \textit{moduli space of $\Theta$-structures} on $N$ extending $\ell_{\vb}$ as the balanced product
\[\Mtheta(N;\ell_{\vb})\coloneqq \Emb_{\vb}(N,(-\infty,0]\times \RR^\infty_+)\underset{\Diff_{\vb}(N)}{\times} \Buncp(N,\Theta).\]We remark that this models the homotopy orbits of the action of $\Diff_{\vb}(N)$ on $\Buncp(N,\Theta).$ Once again, we consider a slight variation of this space.

\begin{defn}
    Let $N$ be a compact $(2n+1)$-manifold triad together with an embedding $\iota:\vb N\hookrightarrow \RR^\infty_+$, such that $\hvb N$ is non-empty, and let $\ell_{\vb}$ be a collared bundle map as above. The \textit{moduli space of $\Theta$-manifold triads of stable type $N$} is the disjoint union
    \[\Msttheta(N;\ell_{\vb})\coloneqq \coprod_{[T]}\Mtheta(T;\ell_{\vb})\]where $[T]$ runs over the set of diffeomorphism classes of manifold triads with $\vb T=\vb N$ that are \textit{stably diffeomorphic} to $N$ relative to $\vb N$ in the sense of \cite[p.5 (a)]{joaoTriads}. 
\end{defn}
Before we proceed, given a pair $(N,\ell_{\vb})$ as above, we fix once and for all a choice of assumptions as in \cite[Assumptions 4.1.1]{joaoTriads}, except \underline{IV} which plays no role here, such that there exists a germ of an embedding $c:(-\varepsilon,0]\times (\RR^{2n}_+,\partial \RR^{2n}_+)\hookrightarrow (N,\hb N)$ such that $c^*\ell_{\vb}$ is in the component of the \textit{basepoint $\Theta$-structure} (see loc.cit. \underline{III}). We consider the following notion of \textit{genus} of a triad $N$ together with a $\Theta$-structure $\ell_N$
\[g^\Theta(N,\ell_N)\coloneqq \sup \left\{g\in \NN~| \begin{array}{c} \text{
   there exists an embedding of pairs } e:(V_g,\hb V_g)\hookrightarrow (N^\circ,\hb N^\circ) \\ \text{such that } e^*\ell_N \text{ is standard in the sense of \cite[Defn. 4.1.4]{joaoTriads}} \\ \text{once restricted along the \textit{g}-many standard embeddings } V_1\subset V_g
\end{array}\right\}\]and we define the \textit{stable genus} of $N$ as $\bar{g}^\Theta(N)\coloneqq \sup \{g^\Theta(N\natural V_k,\ell_{N\natural V_k})-k~|~k\geq 0\}$, where $\ell_{N\natural V_k}$ is given by the gluing of $\ell_N$ with a standard $\Theta$-structure on $V_k$\footnote{Note that this is independent of the choice of standard $\Theta$-structure, since the space of such is path-connected, by a similar argument to \cite[Lemma 4.1.5]{joaoTriads}}. Once again, we consider $\Msttheta(N;\ell_{\vb})$ as a graded space with the degree function given by $\bar{g}^\Theta(-).$ Given a $\Theta$-structure $\ell_{H}$ on $H_{\vb}$ which is standard once pulled back along the preferred embedding of $V_1$ into $H_{\vb}$ and restricts to $\ell_{\vb}$ on $\vb N\times \{0\}$, we obtain a \textit{stabilization map}
\[s(\ell_H):\Msttheta(N;\ell_{\vb})\to \Msttheta(N;\ell_{\vb}')\]where $\ell_{\vb}'$ denotes the restriction of $\ell_H$ to $\vb N\times \{1\}$, given by gluing $(H_{\vb},\ell_H)$ along $\vb N\times \{0\}$. This is a map of graded spaces of degree $1$. Inspired by \cite[Thm. 7.5]{GRWI}, our main theorem will have a weak and a strong form depending on the tangential structures and coefficient systems used. Let us introduce a particularly well-behaved class of tangential structures.

\begin{defn}
    A tangential structure $\Theta:(B,B^\partial)\to (\BO(2n+1),\BO(2n))$ is said to be \textit{spherical} if every $\Theta$-structure on $(D^{2n+1}_+,\partial_1D^{2n+1}_+)$ extends to $(D^{2n+1},\partial D^{2n+1}).$
\end{defn}

\begin{rmk}\label{the sphericity we use}
    Observe that if $\Theta:(B,B^\partial)\to (\BO(2n+1),\BO(2n))$ is spherical then the induced map $\Theta_*:\pi_{2n+1}(B,B^\partial;b)\to \pi_{2n+1}(\BO(2n+1),\BO(2n),*)$ is surjective for every basepoint $b\in B^\partial,$ by the following argument. Fix a basepoint $b\in B^\partial.$ Start by noticing that the tangent classifier $\tau:(D^{2n+1},\partial D^{2n+1})\to (\BO(2n+1),\BO(2n))$ of the manifold $D^{2n+1}$ generates the group $\pi_{2n+1}(\BO(2n+1),\BO(2n),*)$, and hence it suffices to lift $\tau$ along $\Theta_*$, which is equivalent to finding a $\Theta$-structure on the triad $(D^{2n+1},\partial D^{2n+1},\emptyset)$ whose image of the basepoint is $b$. To define such a $\Theta$-structure, we first define a $\Theta$-structure on the \textit{upper hemisphere} $(D^{2n+1}_+,\partial_1D^{2n+1}_+)$ by first fixing an $\Fr$-structure for $\Fr:(*,*)\to (\BO(2n+1),\BO(2n))$ given by a framing on $\partial_1D^{2n+1}_+$ and an extension of its once-stabilized framing to $D^{2n+1}_+$ and post composing it with $(*,*)\to (B,B^\partial)$ given by the inclusion of $b$. Now, since $\Theta$ is spherical, we can extend this $\Theta$-structure to $(D^{2n+1},\partial D^{2n+1}).$
\end{rmk}

%examples of such. Framings is not because it is otherwise framings in one dimension lower would be, not true.

When it comes to coefficient systems, we will consider the effect of $s(\ell_H)$ on homology with local coefficients which are \textit{abelian} in the sense of \cite[247]{GRWI}, i.e. those coefficient systems whose monodromy on nullhomologous loops is trivial, or equivalently, coefficient systems whose action vanishes on the commutators. Given a local system $\L$ on $\Msttheta(N;\ell_{\vb}')$, the stabilization map induces a map
\[s(\ell_H)_*:\H_k(\Msttheta(N;\ell_{\vb})_g;s(\ell_H)^*\L)\to \H_k(\Msttheta(N;\ell_{\vb}')_{g+1};\L)\]

\begin{teo}\label{main with tang}
    Suppose $2n+1\geq 7$ and that $N$ is connected, $\hvb N$ is non-empty, and $(N,\hb N)$ is $2$-connected.
    \begin{enumerate}[label=(\roman*)]
        \item If $\L$ is abelian then the stabilization map $s(\ell_H)_*$ is an epimorphism for $3k\leq g-\usr(\ZZ[\pi_1(N)])$ and an isomorphism for $3k\leq g-\usr(\ZZ[\pi_1(N)])-3$.
        \item If $\Theta$ is spherical and $\L$ is constant, then the stabilization map $s(\ell_H)_*$ is an epimorphism for $2k\leq g-\usr(\ZZ[\pi_1(N)])$ and an isomorphism for $2k\leq g-\usr(\ZZ[\pi_1(N)])-2$.
    \end{enumerate}
\end{teo}

As expected, the proof of the result above will closely follow the one of \cite[Thm. 7.5]{GRWI}, and amounts to a mild modification of the arguments in the previous section. As before, we will only focus on the points where extra care is needed in the case of triads. 

\subsubsection{Proof of \cref{main with tang}.}

This proof essentially hinges on a modification of some steps of \cref{main hinge} to the case where tangential structures are present. As before, we will define an analogous resolution of $\Msttheta(N;\ell_{\vb})$ and prove the analogs of $(i)$ and $(ii)$ in the same way. However, the step $(iii)$ requires a modification (as observed in \cite{GRWI}) for non-spherical tangential structures and non-constant coefficients, which results in a weakening of the main statement. As in loc.cit., we start by collecting some useful properties of spherical tangential structures, establishing the analog of \cref{the twist without tangential}---the crucial step in \cref{main hinge} $(iii)$---in the spherical case, and establishing the necessary weakening for general tangential structures and non-constant coefficients. The following is an analog of \cite[Lemma 7.9]{GRWI}.

\begin{lemma}\label{extending spherical to v1}
    If $\Theta$ is spherical, then any standard $\Theta$-structure on $(V_1,\hb V_1)$ extends to $(V_1\cup_{\vb} D^{2n+1}_+,\hb V_1\cup \partial_1D^{2n+1}_+)\cong (V_1,\partial V_1).$
\end{lemma}
\begin{proof}
    Since $V_1$ and $\hb V_1$ are path-connected, we can assume without loss of generality that both $B$ and $B^\partial$ are path-connected. We start by observing that the space of standard $\Theta$-structures on $(V_1,\hb V_1)$ is path-connected: this follows from the proof of \cite[Lemma 4.1.5]{joaoTriads} (in loc.cit. the notation for this space is $X$), since this space is equivalent to the homotopy pullback $X_0\times_ZX_1$ where $X_0,X_1$ and $Z$ are path-connected and $X_i\to Z$ admits a section for $i=0,1$. Thus, it suffices to construct a $\Theta$-structure on $(V_1,\partial V_1)$ which restricts to a standard structure on $(V_1,\hb V_1).$ Recall from the proof of loc.cit. that $(V_1,\hb V_1)$ admits an $\mathrm{Fr}$-structure (i.e. a framing in the sense of \cite[Section 4.1]{joaoTriads}) for $\mathrm{Fr}:(*,*)\to (\BO(2n+1),\BO(2n))$, which is standard. Observe that any framing on $(V_1,\hb V_1)$ extends to a $\mathrm{fr}$-structure for $\mathrm{fr}:(*,*\times_{\BO(2n+1)}\BO(2n))\to (\BO(2n+1),\BO(2n))$, using the obvious map $\mathrm{Fr}\to \mathrm{fr}$ over $(\BO(2n+1),\BO(2n))$, which is also standard. Since an $\fr$-structure on a triad $(N,\hb N,\vb N)$ is equivalent data as a framing on $N$, any such structure extends uniquely to an $\fr$-structure on the triad $(N,\partial N,\emptyset).$ Thus, we obtain an $\fr$-structure $\xi'$ on $(V_1,\partial V_1)$ which restricts to a standard one on $(V_1,\hb V_1).$ 
    
    Following the proof strategy of \cite[Lemma 7.9]{GRWI}, our goal is now to find a pair $(\overline{B},\overline{B}^\partial)$ together with a commutative diagram
    \begin{equation}\label{square we want to have}
        \begin{tikzcd}
        (B,B^\partial) \arrow[d, "\Theta"] \arrow[r] & (\overline{B},\overline{B}^\partial) \arrow[d, "\overline{\Theta}"] \\
        (\BO(2n+1),\BO(2n)) \arrow[r] & (\BO(2n+1),\BO(2n+1))
    \end{tikzcd}
    \end{equation}satisfying the following property: the canonical square of spaces
    \begin{equation}\label{cartesian square}
    \begin{tikzcd}
        B^\partial \arrow[d]\arrow[r] & \overline{B}^\partial\times_{\BO(2n+1)}\BO(2n) \arrow[d] \\
        B \arrow[r] & \overline{B}
    \end{tikzcd}\end{equation}is $2n$-cartesian. We start by deducing our desired result, provided the existence of such a pair. Denote $X\coloneqq \smash{\overline{B}^\partial\times_{\BO(2n+1)}\BO(2n)}.$ Start by observing that $\xi'$ induces a $\overline{\Theta}$-structure for $\overline{\Theta}:(\overline{B},X)\to (\BO(2n+1),\BO(2n))$ on the triad $(V_1,\partial V_1)$, which restricts to the one induced by the $\fr$-structure on $(V_1,\hb V_1)$. Observe now that the $2n$-cartesianness of \eqref{cartesian square} implies the vanishing of the triad homotopy group $\pi_{2n+1}(\overline{B},X,B)$ as defined in \cite[Defn. 2.1.6]{joaoTriads}; this follows from the long exact sequence relating triad homotopy groups to relative homotopy groups, as defined below loc.cit. Now, observe that there is a pushout square of pairs (represented below on the left)
    \[\begin{tikzcd}
        (\partial_0D^{2n+1}_+,\partial_{01}D^{2n+1}_+) \arrow[d] \arrow[r] & (V_1,\hb V_1) \arrow[d] \\
        (D^{2n+1}_+,\partial_1D^{2n+1}_+) \arrow[r] & (V_1,\partial V_1)
    \end{tikzcd} \quad\quad\quad \begin{tikzcd}
        (V_1,\hb V_1) \arrow[d] \arrow[r] & (B,B^\partial) \arrow[d] \\
        (V_1,\partial V_1) \arrow[r]\arrow[ru, dashed] & (\overline{B},X)
    \end{tikzcd} .\]Recall that we want to find a $\Theta$-structure on $(V_1,\partial V_1)$ restricting to a standard $\Theta$-structure on $(V_1,\hb V_1)$, which is equivalent to the data of a dashed lift on the right square above. However, by the pushout square above on the left (and the definition of triad homotopy groups), this is equivalent to the vanishing of a certain class in $\pi_{2n+1}(\overline{B},X,B)$. However, this group vanishes and, hence, such a dashed lift exists.

    We finish by proving that such $(\overline{B},\overline{B}^\partial)$ exists. We first observe that once we have produced a commutative square of the form \eqref{square we want to have}, checking that \eqref{cartesian square} is $2n$-cartesian amounts to checking whether the cube induced by \eqref{square we want to have} is $2n$-cartesian. The latter condition is, in turn, equivalent to the square 
    \begin{equation}\label{the final square}
        \begin{tikzcd}
            F^\partial\coloneqq\hofib(B^\partial\to \overline{B}^\partial) \arrow[r] \arrow[d] & F\coloneqq\hofib(B\to \overline{B}) \arrow[d]\\
        S^{2n}\simeq \hofib (\BO(2n)\to \BO(2n+1)) \arrow[r] & *\simeq \hofib (\BO(2n+1)\to \BO(2n+1))
        \end{tikzcd}
    \end{equation}being $2n$-cartesian, which is equivalent to the map $F^\partial\to F$ being $2n$-connected and the homomorphism $\pi_{2n+1}(F,F^\partial)\to \pi_{2n+1}(*,S^{2n})$ being surjective. Let us define $\overline{B}$ as the Moore--Postnikov $(2n+1)$-factorization of the map $B\to \BO(2n+1)$. Define $\smash{\overline{B}^\partial}$ to be the Moore--Postnikov $2n$-factorization of the map $B^\partial\to B\to\overline{B}$. The map $\smash{\overline{B}^\partial}\to \overline{B}$ is given by the canonical map from the Moore--Postnikov factorization. To check that the map $F^\partial\to F$ is $2n$-connected, one observes that the square induced by the map of pairs $(B,B^\partial)\to (\overline{B},\smash{\overline{B}^\partial})$ is $2n$-cartesian, by the fact that $B^\partial\to \smash{\overline{B}^\partial}$ is $2n$-connected and $B\to \smash{\overline{B}}$ is $(2n+1)$-connected. To check the second property, we finally use the sphericity condition. Consider the following diagram with the horizontal rows arising from \eqref{the final square}
    \[\begin{tikzcd}
          \pi_{2n+2}(\overline{B},\overline{B}^\partial) \arrow[d]\arrow[r] & \pi_{2n+1}(F,F^\partial) \arrow[d] \arrow[r] & \pi_{2n+1}(B,B^\partial) \arrow[r]\arrow[d, "\Theta_*"]  & \pi_{2n+1}(\overline{B},\overline{B}^\partial)\cong 0\arrow[d]  \\
          0 \arrow[r] & \pi_{2n+1}(*,S^{2n}) \arrow[r, "\cong"] & \pi_{2n+1}(\BO(2n+1),\BO(2n)) \arrow[r]  & 0 
    \end{tikzcd}\]and observe that it suffices that the composite $\pi_{2n+1}(F,F^\partial)\to \pi_{2n+1}(\BO(2n+1),\BO(2n))$ is surjective. Since $\Theta$ is spherical, the map $\Theta_*$ is surjective by \cref{the sphericity we use} and hence this composite is a composition of surjective maps, and hence surjective. This finishes this proof.
    \end{proof}

The following is analogous to \cite[Lemma 7.10]{GRWI} modulo a slight reformulation.

\begin{lemma}\label{the twist with spherical tangential}
    Let $\Theta$ be a spherical structure and let $\ell$ be a standard $\Theta$-structure on $V_2$. If $i_0,i_1:(V_1,\hb V_1)\hookrightarrow (V_2,\hb V_2)$ are disjoint orientation preserving embeddings of pairs into the interior of $V_2$ on which $\ell$ is standard, then there is a diffeomorphism $\sigma\in \Diff_{\vb}(V_2) $ that satisfies $\sigma\circ i_j=i_{1-j}$ for $j=0,1,$ and $\sigma^*\ell\simeq \ell$ relative to $\vb V_2$. 
\end{lemma}
\begin{proof}
    The proof follows analogously to \cite[Lemma 7.10]{GRWI} building on the analogous construction of \cite[Lemma 6.13]{GRWI} alluded to in \cref{the twist without tangential}. The main inputs for \cite[Lemma 7.10]{GRWI} are Lemma 7.9 in loc.cit., which we here replace by \cref{extending spherical to v1}, and a special case of \cite[Prop. 5.8]{GRWStableModuli} for $l=0$. The proof of the latter exploits the concept of \textit{weakly once-stable tangential structures}, whose analog here is the existence of the pair $(\overline{B},\smash{\overline{B}^\partial})$ in the proof of \cref{extending spherical to v1}. To replace this input, one simply uses this analogous property and the analogous proof to \cite[Prop. 5.8]{GRWStableModuli} goes through. We leave the details to the reader.
\end{proof}
%inside this proof, essentially only need to show that one can connect sum structures as long as theta is spherical, i.e. a special case of Stable moduli spaces 5.8

We now turn to the weakening of the statement above for general tangential structures and abelian coefficients. This is the analog of \cite[Lemma 7.11]{GRWI}.

\begin{lemma}\label{the twist with tangential structure}
    Let $\ell$ be a standard $\Theta$-structure on $V_3$ and $i_1,i_2,i_3:(V_1,\hb V_1)\hookrightarrow (V_3,\hb V_3)$ be pairwise disjoint orientation-preserving embeddings of pairs into the interior of $V_3$ on which $\ell$ is standard. Then there is a diffeomorphism $\rho\in \Diff_{\vb}(V_3)$ satisfying the following properties:
    \begin{enumerate}[label=(\roman*)]
        \item $\rho\circ i_2=i_1$,
        \item $\rho^*\ell\simeq \ell$ relative to $\vb V_3$,
        \item the diffeomorphism $\rho$ and homotopy witnessing $\rho^*\ell\simeq \ell$ can be chosen so that the corresponding loop in $\Mtheta(V_3;\ell|_{\vb})$ becomes nullhomologous in $\Mtheta(V_5;\ell|_{\vb})$, where the $\Theta$-structure $\ell$ is extended to $V_5$ from $V_3$ by forming boundary connected sum with a standard structure on $V_2.$
    \end{enumerate}
\end{lemma}
\begin{proof}
    The following is an adaptation of the argument of \cite[Lemma 7.11]{GRWI}. We start by producing the diffeomorphism $\rho$ and afterwards check that it satisfies the desired properties. Start by picking an embedded path between $i_1(V_1)$ and $i_2(V_1)$ which is contained in $\hb V_3$, which is possible since $n\geq 2$. By thickening this path, we obtain an embedding $i_{12}:(V_2,\hb V_2)\hookrightarrow (V_3,\hb V_3)$ into the interior. We can proceed similarly with $i_2$ and $i_3$ in such a way that the resulting embedding $i_{23}:(V_2,\hb V_2)\hookrightarrow (V_3,\hb V_3)$ intersects $i_{12}$ in a regular neighborhood of $i_2(V_1)$; this is possible by choosing a path between $i_2$ and $i_3$ which is disjoint from the first path and from $i_1$, since $n\geq 2$. Pick $\sigma\in \Diff_{\vb}(V_2)$ satisfying \cref{the twist without tangential} and let $\sigma_{12}\in \Diff_{\vb}(V_3)$ (resp. $\sigma_{23}$) be the extension of $\sigma$ along $i_{12}$ (resp. $i_{23}$) by the identity. We define $\rho\coloneqq \sigma_{12}^{-1}\circ \sigma^{-1}_{23}\circ \sigma_{12}\circ \sigma_{23}.$ It is clear that $(i)$ is satisfied. For the remaining properties, we shall prove them for a specific choice of standard $\Theta$-structure $\ell'$, and the general case will follow (as in \cite[Lemma 7.11]{GRWI}) by adapting the argument at the end of the proof of \cite[Lemma 7.10]{GRWI} where the analog of Cor. 7.8 from loc.cit. can be deduced from \cite[Lemma 4.1.5]{joaoTriads} -- details of which we leave to the reader.

    We shall construct $\ell'$ by constructing a standard $\Fr$-structure (recall proof of \cref{extending spherical to v1}) $\xi$ on $V_3$ with the property that $\rho^*\xi\simeq \xi$, and taking $\ell'$ as the associated $\Theta$-structure (using the basepoint $\Theta$-structure, which was fixed as in \cite[Assumptions 4.1.1]{joaoTriads}). Recall from the proof of \cref{extending spherical to v1} that $(V_1,\hb V_1)$ admits a standard $\Fr$-structure $\xi_{V_1}$. We shall take the framing $\xi$ on $V_3$ to be $\xi_{V_1}$ on each image of $i_j$ for each $j$, and proceed by choosing a specific extension to the subspace
    \[(B,A)\coloneqq V_3\backslash \int\left(\bigcup_{j=1}^3i_j(V_1)\right)\cong (D^{2n+1}_+,\partial_1 D^{2n+1}_+\backslash\int(\left(\bigsqcup_{j=1}^3 D^{2n}\right))\]where $\int(N)$ of a triad $(N,\hb N)$ means $(N\backslash \vb N,\hb N\backslash \hvb N)$. By definition, the diffeomorphisms $\sigma_{12},\sigma_{23},$ and $\rho$ restrict to diffeomorphisms of the triad $(B,A)$ which permute the subspaces $i_j(\vb V_1)$ and fix the boundary $\vb V_3\subset B$ pointwise. Hence, to construct an $\Fr$-structure $\xi$ on $V_3$ such that $\rho^*\xi\simeq \xi$, we must find an extension $\xi_0$ from $(\vb B,\partial A)$ (where the structure is already chosen) to $(B,A)$ which is invariant up to homotopy relative to $(\vb B,\partial A)$ under the action of $\rho.$ Let $\xi'$ be any $\Fr$-structure agreeing with the already chosen on $(\vb B,\partial A)$ and denote by $[\xi']$ its homotopy class relative to $(\vb B,\partial A)$. The space of $\Fr$-structures of $(B,A)$ relative to $(\vb B,\partial A)$ is a torsor over the group-like H-space $\Map_{\vb}((B,A),(\SO(2n+1),\SO(2n)))$ of those maps extending the constant map from $(\vb B,\partial A)$. Thus, $\sigma_{23}^*[\xi']$ and $[\xi']$ differ by the action of a (unique) homotopy class of a map
    \[\delta_{23}:(B,A)\to (\SO(2n+1),\SO(2n))\]relative to $(\vb B,\partial A)$, and similarly for $\sigma_{12}$ obtaining a homotopy class $\delta_{12}.$ 
    
    We claim that $\delta_{12}$ and $\delta_{23}$ are homotopic (as maps of pairs) to maps with support inside a ball $(D^{2n+1}_+,\partial_1D^{2n+1}_+)\subset (B,A).$ One can observe that there is a three step filtration $(\vb B,\partial A)\subset(X,X')\subset(B,A)$ where $(\vb B,\partial A)\to(X,X')$ is equivalent to the pushout of $\sqcup_{i=1}^3(S^0,S^0)\to \sqcup_{i=1}^3(D^1,D^1)$ (i.e. the result of attaching $3$ $1$-cells to both spaces in the pair) along three maps $S^0\to \partial A$, just as in \cite[Proof of Lemma 7.11]{GRWI}, and $(X,X')\subset(B,A)$ is equivalent to a pushout of $(\partial_0 D^{2n+1}_+,\partial_{01}D^{2n+1}_+)\to (D^{2n+1}_+,\partial_1 D^{2n+1}_+)$ (i.e. the result of attaching a $2n$-cell on $X'$ and a $(2n+1)$-cell on $X$ whose boundary is the union of the $2n$-cell on $X'$ and the image of $\partial_0D^{2n+1}_+$) given the inclusion of the top cell. Hence to show that $\delta_{12}$ and $\delta_{23}$ are homotopic (as maps of pairs) to maps with support inside a ball $(D^{2n+1}_+,\partial_1D^{2n+1}_+)\subset (B,A),$ it suffices to show that the restriction of these maps to $(X,X')$ is nullhomotopic. However, since the skeleton of $(X,X')$ relative to $(\vb B,\partial A)$ is contained in the boundary, it suffices to show that the restriction to $X'$ is nullhomotopic relative to $\partial A$ (now as a map of spaces and not pairs). This is however checked in the analogous step in loc.cit., hence showing our desired claim. 
    
    Now, just as in loc.cit., the support of $\delta_{12}$ can be made disjoint from the support of $\sigma_{23}|_{(B,A)}$, hence showing that $[\delta_{12}]$ and $[\delta_{23}]$ commute in the group of homotopy classes of maps $(B,A)\to (\SO(2n+1),\SO(2n))$ relative to $(\vb B,\partial A).$ Observe now that $\rho^*[\xi']$ and $[\xi']$ differ by the action of $[\delta_{23}]\cdot [\delta_{12}]\cdot [\delta_{23}]^{-1}\cdot [\delta_{12}]^{-1}$ which vanishes, as these elements commute. Thus, any choice of $\Fr$-structure $\xi'$ on $(B,A)$ satisfies $\rho^*[\xi']=[\xi']$. Since $V_3$ admits an $\Fr$-structure restricting to $\xi_{V_1}$ on each standard copy of $V_1$, $(B,A)$ admits an $\Fr$-structure restricting to $\xi_{V_1}|_{\vb}$ on each $i_{j}(\vb V_1)$ (as any two embeddings of $\vb V_1$ into the interior of $V_3$ are isotopic). The check of the remaining properties follows completely analogously to the corresponding steps in \cite[Lemma 7.11]{GRWI}, so we leave the details to the reader.
\end{proof}

We now define a resolution for the space $\Msttheta(N;\ell_{\vb})$ in the spirit of \cref{resolution of moduli}. For that, we are required to choose a coordinate patch $\partial c:(\RR^{2n}_+,\partial \RR^{2n}_+)\hookrightarrow (\vb N,\hvb N)$ as in \cref{germs on moduli}, which induces the corresponding germ $c_W$ for each $W\in \Mst(N).$ We start by making the following assumptions:
\begin{itemize}
    \item The embeddings $c_{H_{\vb}}:(-\varepsilon,0]\times (\RR^{2n}_+,\partial \RR^{2n}_+)\hookrightarrow (H_{\vb},\hb H_{\vb})$ and $\phi':(V_1,\hb V_1)\hookrightarrow (H_{\vb},\hb H_{\vb})$ hit the same path component of $\hb H_{\vb}$, where $\phi'$ is the preferred embedding of $V_1$ in $H_{\vb}.$
    \item The $\Theta$-structure on $(-\varepsilon,0]\times (\RR^{2n}_+,\partial\RR^{2n}_+)$ given by pulling back $\ell_{H_{\vb}}$ along $c$ is \textit{equal} to the basepoint $\Theta$-structure (recall \cite[Assumptions 4.1.1.\underline{III}]{joaoTriads}.)
\end{itemize}The first assumption can always be assumed, and so can the second, by possibly changing $\ell_{H_{\vb}}$ by a homotopy. Observe that the statement of \cref{main with tang} is invariant under changing the structure $\ell_{\vb}$ up to homotopy, and hence we may assume the above without loss of generality.

Recall \cref{the geometric complexes} of $\K_\bullet(X,c_X)$ for a compact $(2n+1)$-manifold triad $X$ together with germ $c_X$. There is $(0,e_H)\in \K_0(H_{\vb},c_{H_{\vb}})$ as in \cref{the prefered simplex of K(H)} given by choosing an embedded path from the preferred $V_1\subseteq H_{\vb}$ to $(0,c(0))$, thickening it up, and gluing it to $V_1$. Proceeding analogously to the discussion before \cite[Defn. 7.14]{GRWI}, we obtain a $1$-parameter family $\ell_{H}(t)$ of $\Theta$-structures on $H$ (recall \cref{the geometric complex section} for the definition of $H$). The following definition is analogous to \cref{the geometric complexes} and inspired by \cite[Defn. 7.14]{GRWI}.
\begin{defn}
    Let $(W,\ell_W)\in \Msttheta(N;\ell_{\vb})$ together with its germ $c_W$ defined above.
    \begin{enumerate}[label=(\roman*)]\label{the geometric complexes with theta}
        \item Let $\K_0(W,\ell_W)$ be the space of tuples $(t,\phi,\nu),$ where $(t,\phi)\in \K_0(W)=\K_0(W,c_W),$ and $\nu$ is a path in $\Bunc(H,\Theta)$ from $\phi^*\ell_W$ to $\ell_H(t)$ which is constant over $\{0\}\times D^{2n}_+\subset H.$
        \item Let $\K_p(W,\ell_W)\subset (\K_0(W,\ell_W))^{p+1}$ consist of those tuples which give an element of $\K_p(W)$ after forgetting the paths $\nu.$
        \item We topologize $\K_p(W,\ell_W)$ as a subspace of $\K_p(W)\times (\Bunc(H,\Theta)^I)^{p+1}.$ Let $\K_p^\delta(W,\ell_W)$ denote the same underlying set with the discrete topology. As before, the assignments $[p]\mapsto \K_p(W,\ell_W),\K^\delta_p(W,\ell_W)$ define semisimplicial spaces.
        \item Let $\overline{\K}_\bullet(W,\ell_W)\subset \K_\bullet(W,\ell_W)$ be the sub-semisimplicial space consisting of those tuples $((t_i,\phi_i,\nu_i))$ where $((t_i,\phi_i))_i\in \overline{\K}_\bullet(W).$
        \item Let $\K^\delta_\bullet(W,\ell_W)$ be the simplicial complex with vertices $\K^\delta_0(W,\ell_W)$ defined as \cref{the geometric complexes} (v).
    \end{enumerate}
\end{defn}

The following result is the analog of \cref{the actual connectivity we use} for tangential structures.

\begin{prop}\label{the actual connectivity we use theta}
    If $W$ is a compact manifold triad of dimension $2n+1\geq 7$, where $\hvb W$ is non-empty, $\hb W$ is path-connected and $(W,\hb W)$ is $2$-connected, then $|\overline{\K}_\bullet(W,\ell_W)|$ is $\lfloor\frac{\bar{g}^\Theta(W) - \usr(\ZZ[\pi_1(W)])-3}{2} \rfloor$-connected.
\end{prop}
\begin{proof}
    This follows completely analogously to \cite[Prop. 7.15]{GRWI} by adapting the argument of \cref{main geometric theorem} using the quadratic module pair $\I(W,\ell_W)=(I_{n+1}^{\tn}(W,\ell_W)\to I_{n}^{\tn}(\hb W,\ell_{\hb W}),\lambda,\mu)$ where $I_{n+1}^{\tn}(W,\ell_W)\subset I_{n+1}^{\tn}(W)$ of those immersions $i$ that have a trivialization on their normal bundle such that $i^*\ell_W$ on $(TD^{n+1},T\partial D^{n+1})\oplus \underline{\RR}^n$ is \textit{standard} in the sense of \cite[Defn. 4.1.3]{joaoTriads}, and $I_{n}^{\tn}(\hb W,\ell_{\hb W})\subset I_{n}^{\tn}(\hb W)$ is defined as in the discussion before \cite[Prop. 4.13]{Friedrich2017}, together with $\lambda$ and $\mu$ restricted from $\I(W).$ This argument requires the analog of \cite[Lemma 7.7]{GRWI}, which is \cite[Lemma 4.1.5]{joaoTriads}, and analogs of \cref{bound in genus by algebraic} and \cref{bound in stable genus by algebraic} proving that $\bar{g}^\Theta(W)\leq \bar{g}(\I(W,\ell_W))$, which follows by similar arguments, using that \[I_{n+1}^{\tn}(W,\ell_W)\cong\ker\left((\ell_W)_*:\pi_{n+1}(\Fr_{n+1}(W),\Fr_n(\hb W))\to \pi_{n+1}(\Fr_{n+1}(\theta^*\gamma_{2n+1}),\Fr_n((\theta^\partial)^*\gamma_{2n}))\right)\]and similarly for $I_n^{\tn}(\hb W,\ell_{\hb W})$.
\end{proof}

\begin{proof}[Proof of \cref{main with tang}.]
    Unsurprisingly, we now follow the proof of \cite[Thm. 7.5]{GRWI} closely by first defining an augmented semisimplicial graded space $\X^\Theta_\bullet(N)\to \Msttheta(N;\ell_{\vb})$ to be at level $p$ the space of triples $(W,\ell_W;x)$ where $(W,\ell_W)\in \Msttheta(N;\ell_{\vb})$ and $x\in \overline{\K}_p(W,\ell_W)$ topologized as a quotient of the space
    \[\coprod_{[T]}\Emb_{\vb} (T,(-\infty,0]\times \RR^\infty_+)\times \Buncp(T,\Theta)\times \overline{\K}_p(T)\times \left(\Bunc(H,\Theta)^{[0,1]}\right)^{\times p+1}\]where $[T]$ runs over the set of diffeomorphism classes of manifold triads with $\vb T=\vb N$ that are stably diffeomorphic to $N$ relative to $\vb N$. This admits an augmentation given by forgetting the two last pieces of data and hence determines an augmented semisimplicial graded space as mentioned above. Following the proof of \cite[Lemma 7.17]{GRWI} and replacing the appropriate terms, one obtains that $|\X^\Theta_\bullet(N)|\to \Msttheta(N;\ell_{\vb})$ is $\smash{\lfloor\frac{g - \usr(\ZZ[\pi_1(N)])-1}{2} \rfloor}$-connected. Similarly, one shows completely analogously the analogs of Lemmas 7.18 and 7.19 of loc.cit., hence establishing the variant of \cref{main hinge} $(ii)$ for tangential structures. The analog of loc.cit. $(iii)$ splits into a weak and a strong form, which results in our two statements, depending on whether $\Theta$ is spherical and $\L$ is constant. Both forms follow using \cref{the twist with spherical tangential,the twist with tangential structure} instead of \cite[Lemmas 7.10 and 7.11]{GRWI} and running exactly the same strategy. We leave the precise details to the reader.
\end{proof}

\printbibliography

\textsc{Institute of Mathematics, Johannes Gutenberg--Universität Mainz, 55128 Mainz, Germany}

\textit{Email address:} \url{jlobopire@uni-mainz.de}

\textsc{Fakultät für Mathematik, Universität Bielefeld, 33615 Bielefeld, Germany}

\textit{Email address:} \url{vnadig@math.uni-bielefeld.de}

\end{document}